\documentclass[11pt,a4paper]{article}
\usepackage[T1]{fontenc}
\usepackage{lmodern,microtype}
\usepackage[margin=28mm,headheight=14pt]{geometry}
\usepackage{amsmath,amssymb,amsthm,mathtools,esint}
\usepackage{enumitem}
\usepackage[hidelinks]{hyperref}
\usepackage{fancyhdr}
\usepackage{color}
\numberwithin{equation}{section}
\newtheorem{theorem}{Theorem}[section]

\newtheorem{lemma}[theorem]{Lemma}

\newtheorem{conjecture}[theorem]{Conjecture}
\theoremstyle{definition}
\theoremstyle{remark}
\newcommand{\R}{\mathbb R}
\newcommand{\T}{\mathbb T}
\newcommand{\N}{\mathbb N}
\newcommand{\Z}{\mathbb Z}

\newcommand{\diver}{\operatorname{div}}
\newcommand{\curl}{\operatorname{curl}}
\newcommand{\ind}{\mathbf 1}
\newcommand{\norm}[1]{\lVert#1\rVert}
\newcommand{\Norm}[1]{\left\lVert#1\right\rVert}
\newcommand{\abs}[1]{\left\lvert#1\right\rvert}
\newcommand{\set}[1]{\left\{#1\right\}}
\newcommand{\bra}[1]{\left(#1\right)}

\newcommand{\supp}{\operatorname{supp}}
\newcommand{\Lip}{\operatorname{Lip}}

\allowdisplaybreaks[2]
\setlist{topsep=4pt,itemsep=2pt}
\hypersetup{pdftitle={The Sharp Well-Posedness Threshold for Transport and applications to Fluid Equations},pdfauthor={Lucas Huysmans},pdfsubject={Critical uniqueness and logarithmic endpoint nonuniqueness for the continuity equation},pdfkeywords={transport equation, uniqueness, nonuniqueness, critical Sobolev regularity, convex integration}}
\title{The Sharp Well-Posedness Threshold for Transport and applications to Fluid Equations}
\author{Lucas Huysmans\thanks{Max Planck Institute for Mathematics in the Sciences.\newline
E-mail: \href{mailto:lucas.huysmans@mis.mpg.de}{lucas.huysmans@mis.mpg.de}.}}
\date{}
\begin{document}
\maketitle
\begin{abstract}
    We show that solutions to the transport equation $\rho\in L_t^{q_1}L_x^{q_2}$ along a divergence-free vector field $u\in L_t^{p_1}W_x^{1,p_2}$ on the $d$-dimensional torus are unique, and renormalised, under the sharp integrability condition $1/p_i+(1-1/d)1/q_i\le1$, $(p_2,q_2)\ne(d,1)$. This extends the DiPerna-Lions range $1/p_i+1/q_i\le1$, and reaches the nonuniqueness threshold of Bru\'e, Colombo, and Kumar \cite{brue2024sharp}. For the vorticity formulation of the two-dimensional incompressible Euler equations, this improves the Onsager threshold for conservation of energy and vorticity Casimirs to $\omega \in L_t^{3/2}L_x^{3/2}$.
\end{abstract}

\newpage

\section{Introduction}\label{sec:intro}

Let $d\ge2$. We assume $\rho\in L^1([0,T]\times\T^d;\R)$, and $u:[0,T]\times\T^d\to\R^d$ are measurable time-dependent functions on the torus $\T^d=\R^d/\Z^d$, with $u\rho \in L^1([0,T]\times\T^d;\R^d)$. We assume that $(\rho,u)$ solve the transport equation with initial data $\rho_0\in L^1(\T^d;\R)$,
\begin{equation*}\label{eq:continuityintro}
    \begin{cases}
        \partial_t\rho+u\cdot\nabla\rho=0, \quad \diver u=0, \\
        \rho(0,\cdot)=\rho_0,
    \end{cases} \tag{TE}
\end{equation*}
in the sense of distributions. That is, for every space-time Lipschitz $\phi:[0,T]\times\T^d\to\R$ with $\phi(T,\cdot)\equiv0$, we have
\begin{equation}\label{eq:transporttestintro}
    \int_0^T \int_{\T^d} \rho(t,x)\partial_t\phi(t,x)+\rho(t,x)u(t,x)\cdot\nabla\phi(t,x)\,dx\,dt = -\int_{\T^d}\rho_0(x)\phi(0,x)\,dx,
\end{equation}
and, for a.e. $t\in[0,T]$,
\begin{equation*}
    u(t,\cdot) \in W^{1,1}(\T^d;\R^d), \qquad \diver u(t,\cdot) =0.
\end{equation*}

\paragraph*{The sharp Sobolev threshold.} Our main result is the following sharp improvement of the DiPerna-Lions uniqueness criterion $\frac{1}{p}+\frac{1}{q}\le1$ \cite{diperna1989ordinary}.

\begin{theorem}\label{thm:sharpuniqueness}
    Suppose $(\rho,u)$ solve \eqref{eq:continuityintro}. If
    \begin{equation*}
        u\in L_t^{p_1}W_x^{1,p_2}, \qquad \rho \in L_t^{q_1}L_x^{q_2},
    \end{equation*}
    for some $1\le p_i,q_i\le\infty$ satisfying
    \begin{equation}\label{eq:sharpthreshold}
        \frac{1}{p_i}+\bra{1-\frac{1}{d}}\frac{1}{q_i}\le1,
    \end{equation}
    and $(p_2,q_2)\ne(d,1)$. Then $\rho$ is uniquely determined by $\rho_0$ and renormalised in the sense of \cite{diperna1989ordinary}: for every $\beta\in C_b^1(\R)$ with bounded derivative, the density $\beta(\rho) \in L^\infty([0,T]\times\T^d;\R)$ solves \eqref{eq:continuityintro} with initial datum $\beta(\rho_0) \in L^\infty(\T^d;\R)$.
\end{theorem}

\paragraph*{Energy and Casimir conservation for 2D Euler.} The following theorem improves the known criteria for energy and Casimir conservation for the 2D Euler equations.

\medskip
Suppose $\omega\in L^1([0,T]\times\T^2;\R)$, and $u:[0,T]\times\T^2\to\R^2$ are measurable time-dependent functions on the torus $\T^2=\R^2/\Z^2$, with $\omega u \in L^1([0,T]\times\T^2;\R^2)$, and that $(\omega,u)$ solve the 2D Euler vorticity equation with initial data $\omega_0 \in L^1(\T^2;\R)$,
\begin{equation*}\label{eq:2deuler}
    \begin{cases}
        \partial_t \omega + u\cdot\nabla\omega = 0, \quad \curl u = \omega, \\
        \omega(0,\cdot)=\omega_0,
    \end{cases} \tag{2D Euler}
\end{equation*}
in the sense of distributions. That is, for every space-time Lipschitz $\phi:[0,T]\times\T^2\to\R$ with $\phi(T,\cdot)\equiv0$, we have
\begin{equation*}
    \int_0^T \int_{\T^2} \omega\,(\partial_t\phi+u\cdot\nabla\phi)\,dx\,dt
    = -\int_{\T^2}\omega_0(x)\phi(0,x)\,dx,
\end{equation*}
and, for a.e. $t\in[0,T]$, $u(t,\cdot) \in W^{1,1}(\T^2;\R^2)$ and
\begin{equation*}
    \diver u(t,\cdot) =0, \qquad \curl u(t,\cdot) = \omega(t,\cdot), \qquad \int_{\T^2}u(t,x)\,dx=0.
\end{equation*}

\medskip
We say a solution $(\omega,u)$ to \eqref{eq:2deuler} conserves vorticity Casimirs if, for every $\beta\in C^\infty(\R;\R)$ with $\beta(\omega_0)\in L^1(\T^2)$, for a.e.~$t\in[0,T]$,
\begin{equation*}\label{eq:casimirs}
    \int_{\T^2} \beta(\omega(t,x))\,dx = \int_{\T^2} \beta(\omega_0(x))\,dx. \tag{Casimir}
\end{equation*}

\medskip
We say a solution $(\omega,u)$ to \eqref{eq:2deuler} conserves energy if $u\in L_t^\infty L_x^2$, and for a.e. $t\in[0,T]$,
\begin{equation*}\label{eq:energy}
    \int_{\T^2} |u(t,x)|^2\,dx = \int_{\T^2} |u_0(x)|^2\,dx, \tag{Energy}
\end{equation*}
for $u_0 \in L^2(\T^2;\R^2)$ satisfying
\begin{equation*}
    \diver u_0 = 0, \qquad \curl u_0 = \omega_0, \qquad \int_{\T^2}u_0(x)\,dx=0.
\end{equation*}

\medskip
As a corollary of Theorem \ref{thm:sharpuniqueness}, we obtain both energy and Casimir conservation under a single joint condition on the vorticity. This improves upon the Onsager-type threshold $\omega\in L_t^3L_x^{3/2}$ for energy conservation \cite{liu2023energy}, and the DiPerna-Lions renormalisation criterion which gives Casimir conservation for $\omega\in L_t^2L_x^2$ \cite{diperna1989ordinary}.
\begin{theorem}\label{thm:2deuler}
    Suppose $(\omega,u)$ solve \eqref{eq:2deuler}. If
    \begin{equation*}
        \omega \in L^{3/2}_tL^{3/2}_x,
    \end{equation*}
    then $\omega$ is a renormalised solution to \eqref{eq:2deuler} in the sense of \cite{diperna1989ordinary}, conserves vorticity Casimirs \eqref{eq:casimirs}, and conserves energy \eqref{eq:energy}.
\end{theorem}

\paragraph*{A general integrability criterion.} Finally, we give a refinement of Theorem \ref{thm:sharpuniqueness} in terms of the spatial maximal function. For $f \in L^1([0,T]\times\T^d)$, we define
\begin{equation}\label{eq:maximalfunctionintro}
    Mf(t,x) = \sup_{r>0} \frac{1}{|B_r|}\int_{B_r(x)}|f(t,y)|\,dy,
\end{equation}
where $B_r(x)\subset\T^d$ denotes the open ball on the torus.

\begin{theorem}\label{thm:wellposednessintro}
    Suppose $(\rho,u)$ solve \eqref{eq:continuityintro} with $\rho_0\equiv0$. If
    \begin{equation*}
        \int_0^T\int_{\T^d}(M\rho(t,x))^{1-1/d}|\nabla u(t,x)|\,dx\,dt < \infty,
    \end{equation*}
    then $\rho\equiv0$.
\end{theorem}

\medskip \noindent The above results are stated for divergence-free fields on the torus. Extensions to bounded divergence or to the full-space setting of \cite{diperna1989ordinary} may also be shown via similar arguments.

\subsection{Sharpness and comparison with literature}
DiPerna and Lions \cite{diperna1989ordinary} introduced the notion of renormalised solutions and proved uniqueness of distributional solutions to \eqref{eq:continuityintro} under the criterion $u \in L_t^{p_1} W_x^{1,p_2}$, $\rho \in L_t^{q_1}L_x^{q_2}$, for
\begin{equation*}\label{eq:dipernalions}
    \frac{1}{p_i}+\frac{1}{q_i} \le1. \tag{DP-L}
\end{equation*}
The extension to $BV$ fields and the connection with regular Lagrangian flows was shown by Ambrosio \cite{ambrosio2004transport}, see also the lecture notes \cite{ambrosio2014continuity}. Nonuniqueness results beyond the range \eqref{eq:dipernalions} have been obtained for densities which are continuous in time \cite{colombo2025convex,modena2020convex,modena2018non}. For the case of \textit{positive} densities $\rho$, the spatial criterion \eqref{eq:dipernalions} has been improved using the superposition principle in \cite{ambrosio2008transport,ambrosio2014continuity}, which we discuss more below. However, for the general class of (signed) solutions, the original criterion \eqref{eq:dipernalions} has remained the best available for nearly four decades.

\paragraph*{Positive densities and nonuniqueness.}
Caravenna and Crippa \cite{caravenna2016uniqueness,caravenna2021directional} studied uniqueness and transport by the regular Lagrangian flow for locally integrable weak solutions when $u\in L_t^\infty W_x^{1,p}$ with
\begin{equation}\label{eq:caravennacrippa}
    p>d.
\end{equation}
Under this criterion, they established uniqueness among positive solutions $\rho \in L_t^1 L_x^1$. They conjecture that uniqueness holds for all (signed) solutions $\rho \in L_t^1 L_x^1$, and give a sufficient condition in terms of uniqueness of forward-backwards integral curves \cite[Theorem~1.1]{caravenna2021directional}. Theorem \ref{thm:sharpuniqueness} removes this assumption, proving uniqueness for $\rho\in L_t^1 L_x^1$ on the torus when $u\in L_t^\infty W_x^{1,p}$ and $p>d$.

The construction of nonunique weak solutions by convex integration was started by Modena and Sz\'ekelyhidi in \cite{modena2018non,modena2019non}. This shows nonuniqueness of signed solutions for $q=1$ and the range $p<d-1$. Kumar \cite{kumar2023nonuniqueness} later improved this to almost everywhere nonuniqueness of trajectories for $p<d$, establishing sharpness of \eqref{eq:caravennacrippa} away from the critical case $p=d$, which we discuss more below. Modena and Sattig \cite{modena2020convex} improved the constructions in \cite{modena2018non,modena2019non} to give divergence-free fields $u\in C_t^0 W_x^{1,p}$ and nonunique densities $\rho\in C_t^0L_x^q$ under the spatial condition
\begin{equation}\label{eq:convexintegration}
    \frac{1}{p} + \frac{1}{q} > 1 + \frac{1}{d}.
\end{equation}
For positive solutions, Bru\'e, Colombo and De Lellis \cite{brue2021positive} produced nonunique constructions via convex integration under the same range \eqref{eq:convexintegration}. Colombo, Colombo and Kumar \cite{colombo2025convex} gave a recent improvement to this threshold when $p<d$, and explicitly asked for the sharp well-posedness range for sign-changing densities.

\medskip
A further important contribution by Bru\'e, Colombo and De Lellis in \cite{brue2021positive} is a generalisation of the uniqueness threshold \eqref{eq:caravennacrippa} for postive densitites $\rho \in L_t^\infty L_x^q$ with $q>1$. Using the quantitative Lusin-Lipschitz regularity of flows developed by Crippa and De Lellis in \cite{crippa2008estimates}, they obtain uniqueness of positive densities $\rho\in L_t^\infty L_x^q$ when $u\in L_t^1 W_x^{1,p}$ under the strict condition
\begin{equation*}\label{eq:BCDthreshold}
    \frac{1}{p} + \bra{1-\frac{1}{d}}\frac{1}{q}<1. \tag{B-C-D}
\end{equation*}
Subsequently, Bru\'e, Colombo and Kumar \cite{brue2024sharp} constructed divergence-free velocity fields $u\in C_t^0W_x^{1,p}$ with nonunique positive densities $\rho\in C_t^0L_x^q$ in the opposite strict range
\begin{equation*}\label{eq:BCKnonuniqueness}
    \frac{1}{p} + \bra{1-\frac{1}{d}}\frac{1}{q}>1. \tag{B-C-K}
\end{equation*}
This establishes sharpness of the uniqueness criterion \eqref{eq:BCDthreshold} for positive solutions away from equality. However, for signed solutions, the gap between the classical uniqueness condition \eqref{eq:dipernalions} and the nonuniqueness range \eqref{eq:BCKnonuniqueness} remained open. Theorem \ref{thm:sharpuniqueness} resolves this, extending \eqref{eq:BCDthreshold} to signed solutions, including also equality except the critical case $(p,q)=(d,1)$ which we discuss below.

\paragraph*{The critical case $p=d$.} For a vector field $u\in L_t^\infty W_x^{1,d}$, the proof of Theorem \ref{thm:sharpuniqueness} does not cover $q=1$ due to the failure of the Sobolev embedding $W_x^{1,d} \not\hookrightarrow L_x^\infty$. This pair also lies on the boundary of the convex integration range \eqref{eq:convexintegration}. We claim that the constructions of \cite{modena2020convex,modena2018non} can be extended to this critical case, by taking perturbations bounded in $W_x^{1,d}$ but unbounded in $L_x^\infty$. This motivates the following conjecture:
\begin{conjecture}\label{conj:critical}
    For every $d\ge2$, there is a vector field
    \[
        u\in C([0,3];W^{1,d}(\T^d;\R^d))
    \]
    for which \eqref{eq:continuityintro} admits a nonzero solution
    \begin{equation*}
        \rho \in C([0,3];L^1(\T^d;\R)), \qquad \supp_t \rho \subset [1,2], \qquad \rho \ge -1,
    \end{equation*}
    with zero initial datum.
\end{conjecture}
With Conjecture~\ref{conj:critical}, together with the nonuniqueness
range \eqref{eq:BCKnonuniqueness} in \cite{brue2024sharp}, this establishes complete sharpness of the spatial condition in Theorem~\ref{thm:sharpuniqueness},
\begin{equation}\label{eq:spatialintegrability}
    \frac{1}{p}+\bra{1-\frac{1}{d}}\frac{1}{q}\le1,
    \qquad (p,q)\ne(d,1).
\end{equation}

\paragraph*{Temporal integrability.} Theorem \ref{thm:sharpuniqueness} also extends the temporal integrability assumption of \eqref{eq:dipernalions} to 
\begin{equation}\label{eq:temporalintegrability}
    \frac{1}{p_1}+\bra{1-\frac{1}{d}}\frac{1}{q_1} \le 1,
\end{equation}
for $u\in L_t^{p_1}W_x^{1,p_2}$ and $\rho\in L_t^{q_1}L_x^{q_2}$. Although a Lagrangian solution with $\rho_0\in L_x^q$ is bounded in time \cite{diperna1989ordinary}, other distributional solutions can have much weaker time integrability. Cheskidov and Luo \cite{cheskidov2021nonuniqueness,cheskidov2024extreme} exploit temporal intermittency to construct nonuniqueness for $p_1=1$ and any $q_1<\infty$, with smooth spatial densities. Moreover, a refinement of this construction by Wu \cite{wu2023non} gives nonuniqueness precisely for a pair $(p_1,q_1)$ violating \eqref{eq:temporalintegrability}, and any pair $(p_2,q_2)$ satisfying \eqref{eq:spatialintegrability} with equality. Therefore, the time integrability criterion \eqref{eq:temporalintegrability} in Theorem \ref{thm:sharpuniqueness} is sharp, for such spatial regularity.

\paragraph*{Conservation and rigidity for 2D Euler.}
Onsager \cite{onsager1949statistical} identified the spatial H\"older exponent $1/3$ as the threshold of energy conservation for weak solutions of the incompressible Euler equations. The commutator argument of Constantin, E and Titi \cite{constantin1994onsager} and the refinement in \cite{cheskidov2008energy} give, in particular, conservation of energy when
\begin{equation*}\label{eq:onsager}
    u\in L_t^3W_x^{1/3,3}, \tag{Onsager}
\end{equation*}
which can be seen heuristically as the minimum regularity required to take $u$ as a test function against the nonlinearity $u\cdot\nabla u$. The threshold $1/3$ was shown to be sharp by the seminal convex integration constructions of Isett \cite{isett2018proof} and Buckmaster, De Lellis, Sz\'ekelyhidi, and Vicol \cite{buckmaster2017onsager} in three dimensions, and Giri and Radu \cite{giri2024onsager} in two dimensions.

In two dimensions, the Biot-Savart law and Sobolev embedding $W_x^{1,3/2}\hookrightarrow W_x^{1/3,3}$ give a sufficient condition for \eqref{eq:onsager} in terms of the vorticity $\omega=\curl u$
\begin{equation*}\label{eq:energycriterion}
    \omega\in L_t^3 L_x^{3/2}, \tag{2D Onsager}
\end{equation*}
see \cite{cheskidov2016energy,duchon2000inertial,liu2023energy}. Bru\'e, Colombo, and Kumar \cite{brue2026flexibility} conjectured sharpness of the threshold $L_x^{3/2}$, and constructed energy-nonconserving solutions in the weaker range $\omega\in C_t^0 L_x^p$ with $p\le1 + \frac{1}{6500}$, satisfying the momentum equation and the symmetrised weak vorticity equation.

Moreover, in two spatial dimensions, the Euler equations also formally conserve vorticity Casimirs. Their conservation is closely related to the renormalisation property of solutions to the transport equation \cite{akramov2019renormalization,diperna1989ordinary,lopes2006weak}. The classical criterion \eqref{eq:dipernalions} gives renormalisation and therefore Casimir conservation under the condition
\begin{equation*}\label{eq:casimircriterion}
    \omega\in L_t^2L_x^2, \tag{Casimir}
\end{equation*}
with a gap between \eqref{eq:energycriterion} and \eqref{eq:casimircriterion}. We remark that renormalisation and conservation of vorticity Casimirs are also known under weaker assumptions for solutions selected by vanishing-viscosity \cite{ciampa2021strong,crippa2015renormalized}.

In \cite{brue2026flexibility} the authors also specifically ask for the sharp exponent $p$ for renormalisation in the class $\omega \in L_t^\infty L_x^p$ and suggest the energy threshold $p = 3/2$ \eqref{eq:energycriterion} as a candidate. Theorem \ref{thm:2deuler} proves the positive side of this conjecture, establishes renormalisation and Casimir conservation under the joint condition,
\begin{equation}\label{eq:vorticitycriterion}
    \omega \in L_t^{3/2} L_x^{3/2}.
\end{equation}
Moreover, renormalisation immediately then implies that $\omega \in L_t^\infty L_x^{3/2}$, and so \eqref{eq:vorticitycriterion} also improves the time integrability requirement in \eqref{eq:energycriterion}.

The sharp time integrability in \eqref{eq:vorticitycriterion} and \eqref{eq:onsager} remains open. For any $p<3/2$ and $q<\infty$, Cheskidov and Luo \cite{cheskidov2022sharp} constructed energy-nonconserving solutions of the 2D Euler momentum equation with $\omega\in L_t^1L_x^q$ and $u\in L_t^{p}C_x^{1/3}$, curiously reaching the $L_t^{3/2}$ threshold which appears as the vorticity threshold in Theorem \ref{thm:2deuler}.

\medskip
The rigidity question in an Onsager-type problem is to determine what regularity ensures that weak solutions obey a given conservation law \cite{buckmaster2021convex}. In general, it is not clear if ``rigidity'' is a universal phenomenon with a single regularity threshold, or depends on the conservation law in question. For instance, in three dimensions the standard criteria for energy and helicity conservation involve spatial regularity of order $1/3$ and $2/3$ respectively \cite{chae2006conserved,cheskidov2008energy,constantin1994onsager}. In contrast, for the two-dimensional Euler equations, Theorem \ref{thm:2deuler} now gives a single condition for renormalisation, energy, and Casimir conservation simultaneously.

Constructions by convex integration also suggest a broader notion of ``flexibility''. For instance, a nontrivial solution starting from zero already gives nonuniqueness. More generally, one may have an $h$-principle, in the sense that weak solutions are dense among subsolutions in a suitable topology \cite{delellis2012hprinciple}. Rigidity can likewise take several forms, including uniqueness, renormalisation, and conservation. Theorem \ref{thm:2deuler} illustrates how several such restrictions can follow from the same regularity assumption. This raises the question of whether the sharp thresholds coincide and, more generally, whether a common mechanism can explain the onset of rigidity also for other conservation laws. We hope that the methods developed in this paper will shed light on whether there exist more general forms of rigidity also in other equations.

\paragraph*{The Lorentz endpoint.}
The stronger criterion in Theorem \ref{thm:wellposednessintro} is satisfied for the Lorentz endpoint
\begin{equation}\label{eq:lorentzcritical}
    \rho\in L_t^\infty L_x^1, \qquad \nabla u\in L_t^1L_x^{d,1},
\end{equation}
for which the critical Sobolev embedding into $L^\infty$ is restored \cite[Theorem~14]{martin2014fractional}. Indeed, the weak-type $(1,1)$ bound for the maximal function $M$ gives $\norm{(M\rho)^{1-1/d}}_{L_x^{d/(d-1),\infty}}\lesssim \norm{\rho}_{L_x^1}^{1-1/d}$ \cite[Theorem~2.1.6]{grafakos2014classical}, and the Lorentz-H\"older inequality \cite[Theorem~1.4.16]{grafakos2014classical} gives the integrability required by Theorem \ref{thm:wellposednessintro}. We note that the Lorentz condition \eqref{eq:lorentzcritical} also appears in the almost-everywhere uniqueness of trajectories proved by Bru\'e, Colombo and De Lellis \cite[Corollary~10.1]{brue2021positive}.

In particular, the velocity condition \eqref{eq:lorentzcritical} holds for every Leray-Hopf solution of the unforced three-dimensional Navier-Stokes equations. The Foias-Guillop\'e-Temam estimate \cite{foias1981new} (see also \cite{boutros2024phase}) and the energy bound give $\nabla u\in L_t^1L_x^{3,1}$, see \cite{galeati2025almost}. Thus, Theorem \ref{thm:wellposednessintro} gives uniqueness among densities in $L_t^\infty L_x^1$ for the transport equation \eqref{eq:continuityintro} along Leray solutions to the 3D Navier-Stokes equations. This gives a Eulerian counterpart to Galeati's almost-everywhere uniqueness of trajectories along Leray solutions \cite{galeati2025almost}.

\paragraph*{Independent recent results.}
Independent work by Colombo and Sorella \cite{colombo2026optimal} announced a few days ago obtains, by a Lagrangian approach, the same spatial uniqueness range for $u \in L_t^\infty W_x^{1,p}$, $\rho \in L_t^1 L_x^q$ in Theorem \ref{thm:sharpuniqueness}. In contrast, in the present manuscript we develop a new mollification scheme adapted to the solution which replaces the standard commutator estimates. We also remark that Theorem \ref{thm:sharpuniqueness} additionally permits weaker time integrability, obtaining the sharp range for $u \in L_t^{p_1} W_x^{1,p_2}$, $\rho \in L_t^{q_1} L_x^{q_2}$, and is generalised by the criterion in Theorem \ref{thm:wellposednessintro}. Furthermore, it is reasonable to expect that the tools developed in the present paper are sufficiently flexible so as to have applications to a variety of partial differential equations.

\subsection{Proof strategy and motivation}
\paragraph*{A simpler example.} Instead of the standard commutator estimate against a mollifier \cite{akramov2019renormalization,diperna1989ordinary,constantin1994onsager}, we aim to construct a more adapted test function for the distributional transport equation \eqref{eq:transporttestintro}. Specifically, if the distributional trace $\rho(T)$ is represented by $\rho(T,\cdot)\in L^1(\T^d;\R)$, see \cite[Remark~1.3]{ambrosio2014continuity}, then for any space-time Lipschitz $\phi:[0,T]\times \T^d \to \R$,
\begin{equation}\label{eq:tracetransport}
    \int_{\T^d} \rho(T,x) \phi(T,x) \,dx = \int_0^T \int_{\T^d} \rho \left(\frac{\partial \phi}{\partial t} + u\cdot\nabla\phi\right) \,dx \,dt,
\end{equation}
assuming that the initial data is zero, $\rho_0\equiv0$. Therefore, one can show uniqueness by carefully balancing the transport residual $\frac{\partial \phi}{\partial t} + u\cdot\nabla\phi$ against the integrability of $\rho$. When one takes $\phi$ to be the standard mollifier, this residual becomes the commutator estimate in \cite{diperna1989ordinary}. However, for $\rho \in L_t^{q_1}L_x^{q_2}$, we would like to adapt the transport residual to the size of $|\rho(t,x)|$. For instance, a natural starting point is to consider $\phi$ transported backwards by some Lipschitz $\bar{u} \in L_t^\infty W_x^{1,\infty}$ with in general $\diver \bar{u} \ne 0$,
\begin{equation*}
    \begin{cases}
        \partial_t \phi + \bar{u}\cdot\nabla\phi=0, \\
        \phi(T,\cdot)=\phi(T).
    \end{cases}
\end{equation*}
Then, for prescribed Lipschitz $\phi(T)$, by the Cauchy-Lipschitz theory \cite[Section~2]{ambrosio2014continuity}, $\phi$ has sufficient regularity to be taken as a test function for \eqref{eq:transporttestintro}, and \eqref{eq:tracetransport} becomes
\begin{equation}\label{eq:tracetransport2}
    \int_{\T^d} \rho(T,x) \phi(T,x) \,dx = \int_0^T \int_{\T^d} \rho (u-\bar{u})\cdot\nabla\phi \,dx \,dt.
\end{equation}
We can therefore balance the difference $u-\bar{u}$ and the size of $\nabla\phi$ against the integrability of $\rho$. Equation \eqref{eq:tracetransport2} is our replacement for the DiPerna-Lions commutator \cite{diperna1989ordinary}. Consider, for instance
\begin{equation*}
    \bar{u}(t,x) = (u * \varphi_{\epsilon(t)})(t,x),
\end{equation*}
with a time-dependent mollification scale $\epsilon(t)$. The Gronwall estimate for the flow gives,
\begin{gather}
    \norm{\nabla \phi(t)}_{L^\infty} \le \norm{\nabla \phi(T)}_{L^\infty}\exp\left(\int_t^T\norm{\nabla \bar{u}(s)}_{L^\infty}\,ds\right), \label{eq:cauchylipschitzintro}
\end{gather}
where we have the bound
\begin{gather}
    \norm{\nabla \bar{u}(t)}_{L^\infty} \lesssim \epsilon(t)^{-d/p}\norm{\nabla u(t)}_{L^p}. \label{eq:simplegronwall}
\end{gather}
If $\epsilon(t)$ is chosen large enough that the Gronwall bound \eqref{eq:cauchylipschitzintro} is $O(1)$, for instance
\begin{equation}\label{eq:gronwallO1}
    \int_0^T \epsilon(t)^{-\frac{d}{p}}\norm{\nabla u(t)}_{L^p}\,dt \lesssim 1,
\end{equation}
then $\norm{\nabla \phi(t)}_{L^\infty}\lesssim \norm{\nabla \phi(T)}_{L^\infty}$ and we can bound \eqref{eq:tracetransport2} by
\begin{align}
    & \abs{\int_{\T^d} \rho(T) \phi(T) \,dx}\notag \\
    & \lesssim \norm{\nabla \phi(T)}_{L^\infty}\int_0^T \norm{\rho(t)}_{L^q}\norm{u(t)-\bar{u}(t)}_{L^{q'}}\,dt,\notag \\
    & \lesssim \norm{\nabla \phi(T)}_{L^\infty}\int_0^T \epsilon(t)^{1-d/p+d/{q'}}\norm{\rho(t)}_{L^q}\norm{\nabla u(t)}_{L^p}\,dt, \qquad 0\le \frac{1}{p}-\frac{1}{q'}<\frac{1}{d}, \label{eq:simplesobolev}
\end{align}
where in the last line we estimate the difference $u-\bar{u}$ by integrating along line segments and using Young's convolution inequality. Balancing \eqref{eq:simplesobolev} against \eqref{eq:gronwallO1} gives the optimal choice of mollification scale $\epsilon(t)$,
\begin{gather}\label{eq:balanceintro}
    \epsilon(t)^{1-d/p+d/{q'}}\norm{\rho(t)}_{L^q}\norm{\nabla u(t)}_{L^p}\simeq \epsilon(t)^{-d/p} \norm{\nabla u(t)}_{L^p},
\end{gather}
up to a constant $K>0$ so that \eqref{eq:gronwallO1} holds, i.e.
\begin{gather}\label{eq:Kintro}
    \epsilon(t)^{-d/p} = K^{-1}\norm{\rho(t)}_{L^q}^{\theta}, \qquad K = \int_0^T \norm{\rho(t)}_{L^q}^{\theta}\norm{\nabla u(t)}_{L^p}\,dt, \qquad \theta = (d/p)/(1+d/q').
\end{gather}
With this choice, \eqref{eq:simplesobolev} becomes
\begin{equation}\label{eq:globalaprioriintro}
    \int_{\T^d} \rho(T) \phi(T) \,dx \lesssim \norm{\nabla\phi(T)}_{L^\infty}\bra{\int_0^T \norm{\rho(t)}_{L^q}^{\theta}\norm{\nabla u(t)}_{L^p}\,dt}^{1/\theta}.
\end{equation}

\medskip
With uniqueness in mind, we wish to take the test function
\begin{equation}\label{eq:testfunctionintro}
    \phi(T) = \delta^{-d}\varphi((x-x_0)/\delta),
\end{equation}
for a vanishing length scale $\delta>0$, and subsequently integrate the bound \eqref{eq:globalaprioriintro} over $x_0\in\T^d$. To this end, we need to keep track of the support of the test function to balance the size of $\norm{\nabla\phi(T)}_{L^\infty}$. In particular, we will show that, for our desired choice of $\epsilon(t)>0$, a bound of the form
\begin{equation*}
    \supp\phi(t) \subset B_{C\delta}(Z_t(x_0)).
\end{equation*}
holds in terms of a reference flow $Z_t$
\begin{equation*}
    \begin{cases}
        \dot{Z}_t = (u*\varphi_\delta)(t,Z_t), \\
        Z_T = \mathrm{id},
    \end{cases}
\end{equation*}
see Section \ref{sec:preliminarylemmas}, Lemma \ref{lem:referenceflow} for details. Then (provided $\epsilon(t)$ is smaller, say $O(\delta)$) keeping track of supports in the derivation of \eqref{eq:globalaprioriintro} gives, approximately
\begin{equation}\label{eq:localaprioriintro}
    |(\rho*\varphi_\delta)(T,x_0)| \lesssim \delta^{-d-1}\bra{\int_0^T \norm{\rho(t)\ind_{B_{C\delta}(Z_t(x_0))}}_{L^q}^{\theta}\norm{\nabla u(t) \ind_{B_{C\delta}(Z_t(x_0))}}_{L^p}\,dt}^{1/\theta},
\end{equation}
where the norms are taken only over the support $B_{C\delta}(Z_t(x_0))$ with length scale $\delta$, balancing the factor $\delta^{-d-1}$. Note that we have replaced the balance \eqref{eq:Kintro} with,
\begin{equation}\label{eq:localbalanceintro}
    \begin{gathered}
        \epsilon(t)^{-d/p} = K^{-1}\norm{\rho(t)\ind_{B_{C\delta}(Z_t(x_0))}}_{L^q}^{\theta},  \\
        K = \int_0^T \norm{\rho(t)\ind_{B_{C\delta}(Z_t(x_0))}}_{L^q}^{\theta}\norm{\nabla u(t)\ind_{B_{C\delta}(Z_t(x_0))}}_{L^p}\,dt,
    \end{gathered}
\end{equation}
where $\epsilon(t)$ now depends on the choice of $x_0 \in \T^d$ in \eqref{eq:testfunctionintro}. Nonetheless, because the reference flow $Z_t:\T^d\to\T^d$ is independent of $\epsilon(t)$, we may integrate \eqref{eq:localaprioriintro} over $x_0\in \T^d$, (after raising \eqref{eq:localaprioriintro} to the power $\theta<1$) to obtain the global bound
\begin{align*}
    & \int_{\T^d}|(\rho*\varphi_\delta)(T,x_0)|^{\theta}\,dx_0 \\
    & \lesssim \delta^{-(d+1)\theta}\int_0^T \int_{\T^d} \norm{\rho(t)\ind_{B_{C\delta}(Z_t(x_0))}}_{L^q}^{\theta}\norm{\nabla u(t) \ind_{B_{C\delta}(Z_t(x_0))}}_{L^p}\,dx_0\,dt. 
\end{align*}
Because the reference flow $Z_t$ preserves the Lebesgue measure (since $\diver u(t,\cdot)=0$),
\begin{gather*}
    \Norm{\norm{\rho(t)\ind_{B_{C\delta}(Z_t(x_0))}}_{L^q}}_{L_{x_0}^{q}} = |B_{C\delta}|^{1/q}\norm{\rho(t)}_{L^q} \lesssim \delta^{d/q}\norm{\rho(t)}_{L^q}, \\
    \Norm{\norm{\nabla u(t) \ind_{B_{C\delta}(Z_t(x_0))}}_{L^p}}_{L_{x_0}^p} = |B_{C\delta}|^{1/p}\norm{\nabla u(t)}_{L^p} \lesssim \delta^{d/p}\norm{\nabla u(t)}_{L^p}.
\end{gather*}
When $1/p+\theta/q\le 1$, H\"older's inequality over $x_0$ gives,
\begin{align}
    \int_{\T^d}|(\rho*\varphi_\delta)(T,x_0)|^{\theta}\,dx_0 \lesssim \int_0^T \norm{\rho(t)}_{L^q}^{\theta}\norm{\nabla u(t)}_{L^p}\,dt, \label{eq:quasicommutator}
\end{align}
where the prefactors $\delta^{-(d+1)\theta}\delta^{d/p+d\theta/q}$ cancel by the choice of $\theta$ in \eqref{eq:Kintro}. The H\"older requirement $1/p+\theta/q\le1$, together with the choice of $\theta$, become the requirement
\begin{equation*}
    \frac{1}{p}+\bra{\frac{d}{d+1}}\frac{1}{q} \le 1.
\end{equation*}
In this extended integrability range, \eqref{eq:quasicommutator} becomes a `quasi-commutator' bound on the Lebesgue quasi-norm $L^{\theta}$ ($\theta<1$), replacing the standard commutator bound \cite{diperna1989ordinary}. A vanishing version of \eqref{eq:quasicommutator} as $\delta\to0$ would then give uniqueness. However, this argument does not extend to the optimal range
\begin{equation}\label{eq:optimalcondition}
    \frac{1}{p}+\bra{\frac{d-1}{d}}\frac{1}{q}\le1.
\end{equation}
Nonetheless, it illustrates how one may improve upon standard commutator arguments by constructing a test function adapted to the integrability of $\rho(t,x)$. In the remainder of this section, we sketch how one can exploit further freedom in the choice of test function to reach the optimal threshold \eqref{eq:optimalcondition}. In Section \ref{sec:preliminarylemmas} we will state the required geometric lemmas to make this argument precise.

\paragraph*{Space-time mollification.}
Before we can exploit this freedom, we must first repeat the above argument with a space-time dependent mollification scale $\epsilon(t,x)>0$,
\begin{equation*}
    \bar{u}(t,x) = (u*\varphi_{\epsilon(t,x)})(t,x).
\end{equation*}
If $\epsilon(t,\cdot)$ is spatially Lipschitz, $\operatorname{Lip}_x\epsilon(t,\cdot) <1$, then we may replace the competing bounds \eqref{eq:simplegronwall} and \eqref{eq:simplesobolev} by spatially localised inequalities (we refer to Section \ref{sec:preliminarylemmas}, Lemma \ref{lem:flowderivative} and Lemma \ref{lem:sobolevpoincare})
\begin{gather}
    |\nabla \bar{u}(t,x)| \lesssim \int_{B_{\epsilon(t,x)}(x)}\epsilon(t,y)^{-d}|\nabla u(t,y)|\,dy, \label{eq:pointwisegronwall} \\
    \int_{B_{C\delta}(Z_t(x_0))}|\rho(t,x)||u(t,x)-\bar{u}(t,x)|\,dx \lesssim \int_{B_{C'\delta}(Z_t(x_0))} \epsilon(t,x)M\rho(t,x)|\nabla u(t,x)|\,dx, \label{eq:pointwisesobolev}
\end{gather}
where $Mf$ denotes the spatial maximal function \eqref{eq:maximalfunctionintro}. To balance these two terms, we require
\begin{equation}\label{eq:pointwisebalance}
    \epsilon(t,x)M\rho(t,x)|\nabla u(t,x)| \simeq \epsilon(t,x)^{-d} |\nabla u(t,x)|.
\end{equation}
This replaces the balance \eqref{eq:balanceintro}. In particular, we replace the optimal choice \eqref{eq:localbalanceintro} with the space-time dependent choice
\begin{equation}
    \epsilon(t,x)^{-d} = K^{-1}(M\rho(t,x))^{d/(d+1)} , \qquad K = \int_0^T \int_{B_{C\delta}(Z_t(x_0))}(M\rho(t,x))^{d/(d+1)}|\nabla u(t,x)|\,dx\,dt.
\end{equation}
This balance must also satisfy $\operatorname{Lip}_x\epsilon(t,\cdot) <1$ (we refer to Section \ref{sec:preliminarylemmas}, Lemma \ref{lem:epsilonlipschitz}) so that the bounds \eqref{eq:pointwisegronwall} and \eqref{eq:pointwisesobolev} hold. Then repeating the previous argument with the Gronwall bound \eqref{eq:pointwisegronwall} and the `commutator' bound \eqref{eq:pointwisesobolev}, we would improve the `quasi-commutator' bound \eqref{eq:quasicommutator} to
\begin{equation}\label{eq:quasicommutatorlocal}
    \norm{\rho(T)*\varphi_\delta}_{L^{d/(d+1)}} \lesssim \bra{\int_0^T\int_{\T^d} (M\rho(t,x))^{d/(d+1)}|\nabla u(t,x)|\,dx\,dt}^{(d+1)/d},
\end{equation}
with the same exponent $d/(d+1)$. For space-time dependent $\epsilon(t,x)$, we now show how we may improve this exponent.

\paragraph*{The codimension-1 gain.}
Our approach is motivated by the nonuniqueness constructions in \cite{brue2021positive,brue2024sharp,modena2020convex}. We observe that, in each of these constructions, the building blocks are \textit{travelling} packets. In particular, after averaging in time such profiles are concentrated in only $(d-1)$-dimensions. Indeed, if we could replace $d\mapsto d-1$, we would improve \eqref{eq:quasicommutatorlocal} to the sharp exponent $(d-1)/d$ in Theorem \ref{thm:wellposednessintro}.

\medskip
To this end, we exploit the freedom in the choice of test function $\phi(T)$. Currently, we bound the derivative $|\nabla \bar{u}(t,x)|$ over the entire support of the test function $\phi(t)$. However, in order to bound the `commutator' \eqref{eq:tracetransport2}, we need only bound $|\nabla \bar{u}(t,x)|$ on the support of the gradient $\nabla \phi(t)$. By varying the test function $\phi(T)$, we can concentrate the support of $\nabla \phi(t)$ onto a $(d-1)$-dimensional set. For some $r\in(0,\delta)$, consider for instance the indicator function
\begin{gather*}
    \begin{cases}
        \partial_t\phi + \bar{u}\cdot\nabla\phi=0, \\
        \phi(T) = \ind_{B_r(x_0)},
    \end{cases} \implies
    \phi(t) = \ind_{X_t(B_r(x_0))},
\end{gather*}
where $X_t:\T^d \to \T^d$ is the backwards flow along $\bar{u}$. The (distributional) gradient of $\phi(t)$ is then supported on a sphere $X_t(S_r(x_0))$,
\begin{equation*}
    S_r(x_0) = \set{x\in\T^d:|x-x_0|=r}.
\end{equation*}
By varying $r\in(0,\delta)$, we can vary the sphere on which the inverse flow needs to be controlled. In particular, for a space-time Lipschitz vector field $\bar{u}$, the required Gronwall bound on the flow derivative $D(X_t^{-1})$ is
\begin{gather}\label{eq:codimension1cauchylipschitz}
    \sup_{x\in S_r(x_0)}\norm{D(X_t^{-1})(X_t(x))}_{\operatorname{op}} \le \exp\bra{\int_t^T \sup_{x\in S_r(x_0)}|\nabla\bar{u}(s,X_s(x))|\,ds},
\end{gather}
with the supremum only over a sphere $x\in S_r(x_0)$ rather than the entire ball $B_\delta(x_0)$. The extra freedom compared with \eqref{eq:cauchylipschitzintro} is that we do not need to bound \eqref{eq:codimension1cauchylipschitz} for every radius $r\in(0,\delta)$. Instead, we aim only to show that a sufficiently large set of `good' radii $I_\delta\subset (0,\delta)$ exists for which the Gronwall bound \eqref{eq:codimension1cauchylipschitz} is $O(1)$,
\begin{equation}\label{eq:goodradiiintro}
    \int_0^T \sup_{x\in S_r(x_0)}|\nabla\bar{u}(t,X_t(x))|\,dt \le 1, \qquad \text{for all } r\in I_\delta.
\end{equation}
To this end we define the radii which we have not yet discarded by
\begin{equation*}
    I_\delta(t) = \set{r \in(0,\delta):\Gamma_r(t)\le1}, \qquad \Gamma_r(t) := \int_t^T \sup_{x\in S_r(x_0)}|\nabla\bar{u}(s,X_s(x))|\,ds.
\end{equation*}
We can then bound the size of the set of (`bad') discarded radii by an \textit{integral} over the remaining radii $I_\delta(t)$ (we refer to Section \ref{sec:preliminarylemmas}, Lemma \ref{lem:goodradii}),
\begin{align}
    \abs{(0,\delta)\setminus I_\delta(0)} & \le \int_0^T \int_{I_\delta(t)} \sup_{x\in S_r(x_0)}|\nabla\bar{u}(t,X_t(x))| \,dr\,dt. \label{eq:gronwallgoodradiiintro}
\end{align}
This is weaker than bounding the integral of $\norm{\nabla \bar{u}(t)}_{L^\infty}$ as in \eqref{eq:cauchylipschitzintro}. Indeed, restricting the integral to $I_\delta(t)$ allows us to change coordinates (we refer to Section \ref{sec:preliminarylemmas}, Lemma \ref{lem:goodcoordinates}) to obtain the bound
\begin{equation}\label{eq:sharpgronwall}
    \int_{I_\delta(t)} \sup_{x\in S_r(x_0)}|\nabla\bar{u}(t,X_t(x))| \,dr \lesssim \int_{B_{C\delta}(Z_t(x_0))}\epsilon(t,y)^{1-d}|\nabla u(t,y)|\,dy,
\end{equation}
where we have gained of a factor $\epsilon(t,y)$ from the 1-dimensional integral over $r\in I_\delta(t)$. This gain requires controlling the inverse flow for $r\in I_\delta(t)$, so that the support $B_{\epsilon(t,x)}(X_t(x))$ in the estimate \eqref{eq:pointwisegronwall} meets a set of radii $r\in I_\delta(t)$ of measure $O(\epsilon(t,x))$. A bound of $\delta/2$ on \eqref{eq:sharpgronwall} then leaves at least half the radii in $I_\delta(0)$ by \eqref{eq:gronwallgoodradiiintro}. This $O(\delta)$ Gronwall condition replaces the $O(1)$ condition \eqref{eq:gronwallO1}.

\medskip
We now construct an admissible (space-time Lipschitz) test function $\phi$ whose gradient is supported on this set of `good' radii. To this end, we average indicator functions over $r\in I_\delta$,
\begin{equation*}
    \phi(t,x) = \int_{I_\delta}w(r)\ind_{X_t(B_r(x_0))}(x)\,dr, \qquad w(r):I_\delta\to [-1,1].
\end{equation*}
Then by \eqref{eq:codimension1cauchylipschitz} and \eqref{eq:goodradiiintro}, we have the Gronwall bound $\norm{\nabla\phi(t)}_{L^\infty} \lesssim \norm{\nabla \phi(T)}_{L^\infty}$. Therefore, we may bound  by \eqref{eq:pointwisesobolev} the `commutator' \eqref{eq:tracetransport2}, to obtain
\begin{equation}\label{eq:pointwisesobolev2}
    \abs{\int_{\T^d} \rho(T,x)\phi(T,x)\,dx} \lesssim \int_0^T\int_{B_{C'\delta}(X_t(x_0))} \epsilon(t,x)M\rho(t,x)|\nabla u(t,x)|\,dx\,dt.
\end{equation}
Balancing this against the Gronwall requirement \eqref{eq:sharpgronwall} gives the critical balance
\begin{equation*}
    \epsilon(t,x)M\rho(t,x)|\nabla u(t,x)| \simeq \epsilon(t,x)^{1-d} |\nabla u(t,x)|,
\end{equation*}
where we have improved the exponent $d\mapsto d-1$ compared with \eqref{eq:pointwisebalance} due to the gain of a factor of $\epsilon(t,x)$ in \eqref{eq:sharpgronwall}. This replaces the weight $(M\rho)^{d/(d+1)}$ with $(M\rho)^{(d-1)/d}$ in the proposed `quasi-commutator' estimate \eqref{eq:quasicommutatorlocal}, so that a vanishing version as $\delta\to0$ gives uniqueness under the same condition as Theorem \ref{thm:wellposednessintro}. Theorem \ref{thm:sharpuniqueness} follows as a corollary of this more general result.

\subsection{Structure of the paper}
In Section \ref{sec:preliminarylemmas} we state the geometric lemmas needed to prove the main result. We give the complete proofs of the main results in Section \ref{sec:mainproof}. In Section \ref{sec:lemmaproof} we give the proofs of the remaining lemmas.

\section*{Acknowledgements}
The author would like to thank Jan Burczak, Ayman Rimah Said, and L\'aszl\'o Sz\'ekelyhidi~Jr for helpful and stimulating discussions. We also thank Luigi Ambrosio and Gianluca Crippa for drawing the author's attention to the aforementioned work by Colombo and Sorella \cite{colombo2026optimal}.

\section{Notation and preliminary lemmas}\label{sec:preliminarylemmas}
Throughout the remainder of the paper, we work on the unit torus $\T^d=\R^d/\Z^d$. Balls and distances on $\T^d$ are intrinsic; in particular, $|x-y|$ denotes the torus distance. Integrals explicitly over $\R^d$ use periodic lifts and Euclidean distances.

Throughout, we fix an even mollifier $\varphi \in C_c^\infty(\R^d;\R)$ depending only on $d\ge2$ with $\varphi\ge0$, supported on $\{x\in\R^d:|x|\le 1\}$, and unit mass $\int_{\R^d}\varphi=1$. We denote the rescaled mollifier by
\begin{equation}\label{eq:mollifier}
    \varphi_\delta(x) = \delta^{-d}\,\varphi\bra{\frac{x}{\delta}}.
\end{equation}

For $f \in L^1([0,T]\times\T^d)$, we also define the (spatial) maximal function
\begin{equation}\label{eq:maximalfunction}
    Mf(t,x) = \sup_{r>0} \frac{1}{|B_r|}\int_{B_r(x)}|f(t,y)|\,dy,
\end{equation}
where $B_r(x)\subset\T^d$ denotes the open ball on the torus.

We now briefly state the key geometric lemmas needed to prove our main result. We postpone their proofs until Section \ref{sec:lemmaproof}.

\paragraph*{Construction of a Lipschitz mollification scale.} When $\epsilon(x) <\infty$, the scale satisfies the balance $M\rho(t,x) \gtrsim K\epsilon(x)^{-d}$.

\begin{lemma}\label{lem:epsilonlipschitz}
    For $\kappa,K>0$, and $ f \in L^1(\T^d;\R)$, define
    \begin{equation}\label{eq:epsilonlipschitz}
        \epsilon(x) = \inf\set{h\ge0:\int_{B_{h/\kappa}(x)} | f(y)|\,dy\ge K} \le \infty,
    \end{equation}
    where an empty infimum is understood as $\infty$. Then, either
    \begin{equation*}
        \norm{ f}_{L^1}< K,
    \end{equation*}
    and $\epsilon \equiv\infty$ is everywhere infinite, or $\epsilon$ is everywhere finite, positive, $\kappa$-Lipschitz, and for every $x\in\T^d$
    \begin{gather*}
        \int_{B_{\epsilon(x)/\kappa}(x)} | f(y)|\,dy = K.
    \end{gather*}
\end{lemma}

\paragraph*{The derivative of the mollified vector field.} See also \cite[Proposition~4.1]{HintermuellerPapafitsorosRautenberg2020}.
\begin{lemma}\label{lem:flowderivative}
    Suppose $\epsilon(x):\T^d \to (0,\infty)$ is $\kappa$-Lipschitz. For $u\in W^{1,1}(\T^d;\R^d)$, define
    \begin{align*}
        \bar{u}(x) = (u * \varphi_{\epsilon(x)})(x),
    \end{align*}
    then,
    \begin{equation}\label{eq:flowderivative}
        |\nabla \bar{u}(x)| \le C(1+\kappa)\epsilon(x)^{-d}\int_{B_{\epsilon(x)}(x)}|\nabla u(y)|\;dy, \qquad \text{for a.e. } x\in\T^d,
    \end{equation}
    where the constant $C>0$ depends only on the choice of mollifier $\varphi\in C_c^\infty(\R^d)$, and the dimension $d\ge1$.
\end{lemma}

\paragraph*{The reference flow.}

\begin{lemma}\label{lem:referenceflow}
    Let $ f \in L^1(\T^d;\R)$, $u\in W^{1,1}(\T^d;\R^d)$. Let $\epsilon>0$, $\delta \ge \epsilon$, $x \in B_\delta(z)$, and suppose, for some $K>0$,
    \begin{equation*}
        \int_{B_{2\epsilon}(x)}| f(y)|\,dy \ge K.
    \end{equation*}
    Then,
    \begin{equation*}
        \abs{(u*\varphi_{\epsilon})(x)-(u*\varphi_\delta)(z)} \le C K^{-(d-1)/d}\int_{B_{2\delta}(z)}(M f(x))^{1-1/d}|\nabla u(x)|\,dx,
    \end{equation*}
    where $C>0$ depends only on the choice of mollifier $\varphi \in C_c^\infty$, and the dimension $d\ge2$.
\end{lemma}

\paragraph*{The set of `good' radii.}

\begin{lemma}\label{lem:goodradii}
    Suppose $(r,t)\mapsto \Gamma_r(t)$ is jointly measurable. For every $r\in(0,\delta)$, suppose $\Gamma_r(t) \ge 0$ is absolutely continuous in $t\in [0,T]$, and $\Gamma_r(T) = 0$. Define the set of `good' radii
    \begin{equation*}
        I_\delta(t) = \{r\in(0,\delta):\Gamma_r(t) \le 1\},
    \end{equation*}
    then
    \begin{equation*}
        |(0,\delta) \setminus I_\delta(0)| \le \int_{0}^T \left(\int_{I_\delta(t)} -\partial_t\Gamma_r(t)\,dr\right) dt,
    \end{equation*}
    provided $\ind_{I_\delta(t)} \partial_t\Gamma_r(t)$ is integrable in $(r,t)$.
\end{lemma}

\paragraph*{Changing coordinates at `good' radii.}
\begin{lemma}\label{lem:goodcoordinates}
    Let $r: \T^d \to \R$ be a Lipschitz coordinate, $\norm{\nabla r}_{L^\infty(\T^d)} <\infty$. For any $y\in \T^d$, define the $r$-neighbourhood
    \begin{equation*}
        r(B_\epsilon(y)) = \set{r(z):z\in B_\epsilon(y)}.
    \end{equation*}
    Then, for any Borel subset $I_\delta \subset \R$ (of `good' radii), we bound the Lebesgue measure of the set
    \begin{equation*}
        \abs{I_\delta\cap r(B_\epsilon(y))} \le 2\epsilon \norm{\ind_{I_\delta}(r)\nabla r}_{L^\infty(\T^d)}.
    \end{equation*}
\end{lemma}

\paragraph*{The test function.} 

\begin{lemma}\label{lem:testfunction}
    Let $X_t:\T^d\to\T^d$, $t\in[0,T]$ solve
    \begin{equation*}
        \begin{cases}
            \dot{X_t}=\bar{u}(t,X_t), \\
            X_T = \operatorname{id},
        \end{cases}
    \end{equation*}
    along a Lipschitz vector field $\bar{u} \in L^\infty([0,T];W^{1,\infty}(\T^d;\R^d))$. Let $x_0\in\T^d$. Suppose, for a Borel set $I\subset (0,\delta)$, for all $t\in[0,T]$
    \begin{equation*}
        \norm{D (X_t^{-1})(x)}_{\mathrm{op}}\le \exp(1) \qquad \text{for a.e. } x \text{ with } |X_t^{-1}(x)-x_0| \in I.
    \end{equation*}
    For some measurable weight $w(r):I \to [-1,1]$ supported on $I$, define
    \begin{gather*}
        \phi(t,x) = \int_{I} \ind_{X_t(B_r(x_0))}(x)\,w(r)dr.
    \end{gather*}
    Then
    \begin{equation*}
        \partial_t\phi + \bar{u}\cdot\nabla\phi = 0, \qquad \Lip_x \phi(t,\cdot) \le \exp(1), \qquad \phi \in W^{1,\infty}([0,T]\times\T^d;\R).
    \end{equation*}
\end{lemma}

\paragraph*{The Sobolev-Poincare `Commutator' estimate.}

\begin{lemma}\label{lem:sobolevpoincare}
    Let $ f \in L^1(\T^d;\R)$, $u\in W^{1,1}(\T^d;\R^d)$. Suppose $\epsilon:\T^d\to(0,\infty)$ is $1/2$-Lipschitz, and, for some $K\ge0$, for all $x\in \T^d$,
    \begin{equation*}
        \int_{B_{2\epsilon(x)}(x)}| f(y)|\,dy \le K.
    \end{equation*}
    Fix some $z \in \T^d$ and $0<\delta \le 1/4$, and suppose additionally that for all $x \in B_\delta(z)$,
    \begin{equation*}
        \epsilon(x) \le \delta.
    \end{equation*}
    Then, for the even mollifier $\varphi \in C_c^\infty(\R^d;\R)$ \eqref{eq:mollifier}, and any $A\in \R^{d\times d}$,
    \begin{gather*}
        \int_{B_\delta(z)}| f(x)||u(x)-u*\varphi_{\epsilon(x)}(x)|\,dx \le C K^{1/d}\int_{B_{2\delta}(z)}(M f(x))^{1-1/d}|\nabla u(x)-A|\,dx,
    \end{gather*}
    where $Mf$ denotes the maximal function
    \begin{equation*}
        Mf(x) = \sup_{r>0}\frac{1}{|B_r|} \int_{B_r(x)}|f(y)|\,dy,
    \end{equation*}
    and $C>0$ depends only on the choice of mollifier $\varphi \in C_c^\infty$, and the dimension $d\ge2$.
\end{lemma}

\paragraph*{Weighted Sobolev estimate.} For the case $\epsilon(t,\cdot)\equiv\infty$.

\begin{lemma}\label{lem:sobolevpoincareinfty}
    Let $f \in L^1(\T^d;\R)$, $u\in W^{1,1}(\T^d;\R^d)$. Then, for any $0<\delta\le1/4$,
    \begin{gather*}
        \int_{B_\delta(z)}| f(x)||u(x)-(u*\varphi_\delta)(z)|\,dx \le C \norm{ f}_{L^1(B_\delta(z))}^{1/d}\int_{B_{\delta}(z)}(M_{2\delta} f(x))^{1-1/d}|\nabla u(x)|\,dx,
    \end{gather*}
     where $M_\delta f$ denotes the \textit{local} maximal function
    \begin{equation*}
        M_\delta f(x) = \sup_{0<r<\delta}\frac{1}{|B_r|} \int_{B_r(x)}|f(y)|\,dy,
    \end{equation*}
    and $C>0$ depends only on the choice of mollifier $\varphi \in C_c^\infty$, and the dimension $d\ge2$.
\end{lemma}

\section{Proof of main results}\label{sec:mainproof}
We assume $\rho\in L^1([0,T]\times\T^d;\R)$, and $u:[0,T]\times\T^d\to\R^d$ is measurable, with $u\rho \in L^1([0,T]\times\T^d;\R^d)$, and that $\rho$ solves the continuity equation
\begin{equation*}
    \begin{cases}
        \partial_t\rho+\nabla\cdot(u\rho)=0, \\
        \rho(0,\cdot)=0,
    \end{cases}
\end{equation*}
in the sense of distribution. That is, for every space-time Lipschitz $\phi:[0,T]\times\T^d\to\R$ with $\phi(T)=0$, we have
\begin{equation*}
    \int_0^T \int_{\T^d} \rho(t,x)(\partial_t+u(t,x)\cdot\nabla)\phi(t,x)\,dx\,dt = 0.
\end{equation*}
For every smooth spatial test function $\psi \in C^\infty(\T^d;\R)$, the pairing with $\rho(t)$ has an absolutely continuous representative since $\rho u\in L^1$. This defines a distributional trace at every $t$. For a.e. $t$ it is represented by $\rho(t,\cdot)\in L^1(\T^d;\R)$, see \cite[Remark~1.3]{ambrosio2014continuity}. At those times, for every space-time Lipschitz $\phi:[0,T]\times\T^d\to\R$,
\begin{equation}\label{eq:continuitytrace}
    \int_{\T^d} \rho(t)\phi(t)\,dx = \int_0^t \int_{\T^d} \rho(s,x)(\partial_s+u(s,x)\cdot\nabla)\phi(s,x)\,dx\,ds.
\end{equation}

The follow is a re-statement of Theorem \ref{thm:wellposednessintro}.

\begin{theorem}\label{thm:wellposedness}
    Assume $\rho\in L^1([0,T]\times\T^d;\R)$, and $u:[0,T]\times\T^d\to\R^d$ is measurable, with $u\rho \in L^1([0,T]\times\T^d;\R^d)$. Assume, for a.e. $t\in[0,T]$,
    \begin{equation*}
        u(t,\cdot) \in W^{1,1}(\T^d;\R^d), \quad \diver u(t,\cdot) =0.
    \end{equation*}
    Suppose $\rho$ solves
    \begin{equation*}
        \begin{cases}
            \partial_t\rho+\nabla\cdot(u\rho)=0, \\
            \rho(0,\cdot)=0,
        \end{cases}
    \end{equation*}
    in the sense of distribution. If
    \begin{equation*}
        \int_0^T\int_{\T^d}(M\rho(t,x))^{1-1/d}|\nabla u(t,x)|\,dx\,dt < \infty,
    \end{equation*}
    then $\rho\equiv0$.
\end{theorem}
\begin{proof}
    Fix some $T_0\in[0,T]$ such that the distributional trace is represented by $\rho(T_0)\in L^1(\T^d;\R)$. We note that this holds for a.e. $T_0\in[0,T]$, by \eqref{eq:continuitytrace}. We will show that $\rho(T_0)=0$, and so restrict our attention to the time interval $[0,T_0]$. First, we truncate $u$ so that it lies in $L^\infty([0,T_0];W^{1,1}(\T^d;\R^d))$. Fix $N\in\N$ and define
    \begin{equation*}
        u_N(t,x) = \begin{cases}
            u(t,x) & \quad \text{if } \norm{u(t,\cdot)}_{W^{1,1}}\le N, \\
            0 & \quad \text{otherwise},
        \end{cases}
    \end{equation*}
    then $\norm{u_N}_{L_t^\infty W_x^{1,1}} \le N$. Fix some $x_0\in \T^d$, $0<\delta<1/8$. We will construct a test function with gradient supported on `good' radii to bound the local average
    \begin{equation*}
        \inf_{r\in(0,\delta)}\frac{1}{|B_r|}\abs{\int_{B_r(x_0)}\rho(T_0,x)\,dx}.
    \end{equation*}
    We note that at a Lebesgue point $x_0$ of $\rho(T_0)$, this converges to $|\rho(T_0,x_0)|$ as $\delta\to0$. To give estimates independent of the construction, we define a reference flow
    \begin{equation}\label{eq:reference}
        \begin{cases}
            \dot{Z}_t = (u_N * \varphi_{2\delta})(t,Z_t), \\
            Z_{T_0} = \operatorname{id}.
        \end{cases}
    \end{equation}
    Define the reference center and reference velocity
    \begin{equation}\label{eq:referencecenter}
        z_t = Z_t(x_0), \qquad v_t = \dot{z}_t = (u_N * \varphi_{2\delta})(t,Z_t(x_0)).
    \end{equation}

    \medskip \noindent \textbf{Step 1.} We now construct the smoothed flow $\bar{u}$. To this end, we define the following space-time dependent smoothing scale. Fix some $K>0$ (to be chosen later) and define,
    \begin{equation*}
        \epsilon(t,x) = \inf\set{h\ge0: \int_{B_{2h}(x)\cap B_{2\delta}(z_t)}|\rho(t,y)|\,dy \ge K}.
    \end{equation*}
    By Lemma \ref{lem:epsilonlipschitz} with $f = \rho(t,\cdot) \ind_{B_{2\delta}(z_t)}$, either
    \begin{equation*}
        \int_{B_{2\delta}(z_t)}|\rho(t,y)|\,dy < K,
    \end{equation*}
    and then $\epsilon(t,\cdot)\equiv \infty$ everywhere, or $\epsilon(t,\cdot):\T^d\to(0,\infty)$ is everywhere finite, positive, $1/2$-Lipschitz, and for every $x\in\T^d$,
    \begin{equation}\label{eq:finiteepsilon}
        \int_{B_{2\epsilon(t,x)}(x)\cap B_{2\delta}(z_t)}|\rho(t,y)|\,dy = K,
    \end{equation}
    and for every $x\in B_{2\delta}(z_t)$,
    \begin{equation}\label{eq:epsilonbound}
        \epsilon(t,x)\le2\delta.
    \end{equation}
    We now fix some $\epsilon_0>0$ and define
    \begin{equation}\label{eq:mollifiedvectorfield}
        \bar{u}(t,x) = \begin{cases}
            (u_N*\varphi_{\epsilon(t,x)})(t,x) & \quad \text{if } \epsilon_0 \le \inf_{\T^d}\epsilon(t,\cdot)<\infty, \\
            v_t & \quad \text{otherwise}.
        \end{cases}
    \end{equation}
    Since $\epsilon_0>0$, and $u_N \in L_t^\infty W_x^{1,1}$, then by Lemma \ref{lem:flowderivative},
    \begin{equation*}
        \bar{u} \in L^\infty([0,T_0];W^{1,\infty}(\T^d;\R^d)).
    \end{equation*}

    \medskip
    We may now define the backwards flow $X_t:\T^d\to\T^d$ along $\bar{u} \in L_t^\infty W_x^{1,\infty}$ for every $t\in[0,T_0]$,
    \begin{equation*}
        \begin{cases}
            \dot{X}_t = \bar{u}(t,X_t), \\
            X_{T_0} = \operatorname{id}.
        \end{cases}
    \end{equation*}
    By the Cauchy-Lipschitz theorem \cite[Section~2]{ambrosio2014continuity}, the backward flow $X_t$ exists, is unique, and for every $t\in[0,T_0]$, $X_t:\T^d\to\T^d$ is a bi-Lipschitz homeomorphism. In particular, we have the Gronwall bound
    \begin{equation}\label{eq:cauchylipschitz}
        \norm{D (X_t^{-1})(X_t(x))}_{\mathrm{op}} \le \exp\bra{\int_t^{T_0} |\nabla\bar{u}(s,X_s(x))|\,ds}, \qquad \text{for a.e. } x\in\T^d,
    \end{equation}
    and, by Lemma \ref{lem:flowderivative},
    \begin{equation}\label{eq:pointwiseflowderivative}
        |\nabla\bar{u}(t,x)| \lesssim \epsilon(t,x)^{-d}\int_{B_{\epsilon(t,x)}(x)}|\nabla u_N(t,y)|\,dy, \qquad \text{for a.e. } x\in\T^d.
    \end{equation}
    From now on we fix bounded, measureable representatives $D(X_t^{-1})$ and $\nabla \bar{u}$ such that \eqref{eq:cauchylipschitz} and \eqref{eq:pointwiseflowderivative} hold for \textit{every} $(t,x)\in[0,T]\times\T^d$.

    \medskip
    We must first show that the set $X_t(B_\delta(x_0))$ is contained in the reference set $B_{2\delta}(z_t)$, so that our later bounds depend only on $x_0$ and $\delta>0$. By \eqref{eq:mollifiedvectorfield}, \eqref{eq:referencecenter}, and Lemma \ref{lem:referenceflow} with $f=\rho(t,\cdot)\ind_{B_{2\delta}(z_t)}$, for $x \in B_{2\delta}(z_t)$ we have the bound
    \begin{align*}
        |\bar{u}(t,x)-v_t| & = \begin{cases}
            |(u_N*\varphi_{\epsilon(t,x)})(t,x) - (u_N*\varphi_{2\delta})(t,z_t)| & \quad \text{if } \epsilon_0 \le \inf_{\T^d}\epsilon(t,\cdot) < \infty \\
            0 & \quad \text{otherwise.}
        \end{cases} \\
        & \lesssim K^{-(d-1)/d}\int_{B_{4\delta}(z_t)} (M (\rho \ind_{B_{2\delta}(z_t)})(t,y))^{1-1/d}|\nabla u(t,y)|\,dy.
    \end{align*}
    Therefore,
    \begin{equation*}
        \int_0^{T_0} \norm{\bar{u}(t,x)-v_t}_{L^\infty(B_{2\delta}(z_t))}\,dt \lesssim K^{-(d-1)/d}\int_0^{T_0}\int_{B_{4\delta}(z_t)} (M \rho)^{1-1/d}|\nabla u|\,dy\,dt
    \end{equation*}
    We now choose
    \begin{equation}\label{eq:Kcondition}
        K \ge \bra{\frac{C_0\mathcal{I}_\delta}{\delta}}^{d/(d-1)}, \qquad \mathcal{I}_\delta = \int_0^{T_0}\int_{B_{4\delta}(z_t)} (M \rho)^{1-1/d}|\nabla u|\,dy\,dt,
    \end{equation}
    (if $\mathcal{I}_\delta=0$, we may choose any $K>0$) with $C_0$ large enough that
    \begin{equation*}
        \int_0^{T_0} \norm{\bar{u}(t,x)-v_t}_{L^\infty(B_{2\delta}(z_t))}\,dt \le \delta/2.
    \end{equation*}
    Then, by \eqref{eq:referencecenter}, for every $t\in[0,T_0]$,
    \begin{equation}\label{eq:referenceflow}
        X_t(\overline{B_\delta(x_0)})\subset B_{2\delta}(z_t).
    \end{equation}
    
    \medskip
    Fix a radius $r\in(0,\delta)$ and write $S_r(x_0)=\set{x\in\T^d:|x-x_0|=r}$. To bound the Gronwall factor \eqref{eq:cauchylipschitz} over the sphere $X_t(S_r(x_0))$, we first define the accumulated Gronwall cost
    \begin{equation*}
        \Gamma_r(t) = \int_t^{T_0}\sup_{x\in X_s(S_r(x_0))}|\nabla\bar{u}(s,x)|\,ds,
    \end{equation*}
    which is absolutely continuous with respect to $t\in[0,T_0]$, with $|\partial_t\Gamma_r(t)|\le\norm{\nabla\bar{u}}_{L_t^\infty L_x^\infty}$. By \eqref{eq:cauchylipschitz},
    \begin{equation}\label{eq:gronwallspherebound}
        \sup_{x\in X_t(S_r(x_0))}\norm{\nabla X_t^{-1}(x)}_{\mathrm{op}}\le\exp(\Gamma_r(t)).
    \end{equation}
    For $t\in [0,T_0]$, by \eqref{eq:pointwiseflowderivative} when $\epsilon_0 \le \inf_{\T^d}\epsilon(t,\cdot)<\infty$ (and $\partial_t\Gamma_r(t)=0$ otherwise, since $\nabla v_t=0$),
    \begin{equation}\label{eq:gronwallderivative2}
        0 \le -\partial_t\Gamma_r(t) \lesssim \sup_{x\in X_t(S_r(x_0))}\epsilon(t,x)^{-d}\int_{B_{\epsilon(t,x)}(x)}|\nabla u_N(t,y)|\,dy.
    \end{equation}
    We do not hope to bound $\partial_t\Gamma_r(t)$ for every radius $r\in(0,\delta)$. Instead, define the set of `good' radii at time $t\in[0,T_0]$,
    \begin{equation}\label{eq:goodradii4}
        I_\delta(t) = \set{r\in(0,\delta):\Gamma_r(t)\le1}.
    \end{equation}
    Then, by Lemma \ref{lem:goodradii}, we have the bound
    \begin{equation}\label{eq:goodradiibound}
        \abs{(0,\delta)\setminus I_\delta(0)} \le \int_0^{T_0}\int_{I_\delta(t)}-\partial_t\Gamma_r(t)\,dr\,dt.
    \end{equation}
    Now, by \eqref{eq:gronwallderivative2}, for $t\in[0,T_0]$ with $\epsilon_0\le\inf_{\T^d}\epsilon(t,\cdot)<\infty$,
    \begin{equation*}
        \int_{I_\delta(t)} -\partial_t\Gamma_r(t)\,dr \lesssim \int_{I_\delta(t)} \sup_{x\in X_t(S_r(x_0))} \bra{\epsilon(t,x)^{-d}\int_{B_{\epsilon(t,x)}(x)}|\nabla u(t,y)|\,dy}\,dr.
    \end{equation*}
    We now wish to exchange $\epsilon(t,x)$ with $\epsilon(t,y)$. Since $\epsilon(t,\cdot)$ is $1/2$-Lipschitz we may bound, for $|y-x|\le\epsilon(t,x)$,
    \begin{equation*}
        |\epsilon(t,y) - \epsilon(t,x)| \le \frac{1}{2} \abs{y - x} \le \frac{1}{2}\epsilon(t,x),
    \end{equation*}
    and so
    \begin{equation*}
        \frac{2}{3}\epsilon(t,y) \le \epsilon(t,x) \le 2\epsilon(t,y).
    \end{equation*}
    Therefore, using also that $x \in X_t(B_\delta(x_0))\subset B_{2\delta}(z_t)$ by \eqref{eq:referenceflow}, and therefore $\epsilon(t,x) \le 2\delta$ by \eqref{eq:epsilonbound}
    \begin{align*}
        & \int_{I_\delta(t)} \sup_{x\in X_t(S_r(x_0))} \bra{\epsilon(t,x)^{-d}\int_{B_{\epsilon(t,x)}(x)}|\nabla u(t,y)|\,dy}\,dr \\
        & \lesssim \int_{I_\delta(t)} \sup_{x\in X_t(S_r(x_0))} \int_{B_{4\delta}(z_t)} {\epsilon(t,y)}^{-d}|\nabla u(t,y)|\ind_{|x-y|<2\epsilon(t,y)}\,dy\,dr.
    \end{align*}
    We now change coordinates. Fix $t\in[0,T_0]$, for $y\in\T^d$ we define the radial coordinate
    \begin{gather}
            r_t(y)=\abs{X_t^{-1}(y)-x_0}, \qquad |\nabla r_t(y)| \le \norm{D (X_t^{-1})(y)}_{\mathrm{op}} \quad \text{a.e.},\notag \\
            r_t(B_{2\epsilon}(y))=\set{r_t(z):z \in B_{2\epsilon}(y)}, \label{eq:radialcoordinateestimates}
    \end{gather}
    equivalently,
    \begin{equation*}
        r_t(B_{2\epsilon}(y)) = \set{r\ge0:B_{2\epsilon}(y)\cap X_t(S_r(x_0))\ne\emptyset},
    \end{equation*}
    so that
    \begin{equation*}
        \sup_{x\in X_t(S_r(x_0))} \ind_{|x-y|<2\epsilon} = \ind_{B_{2\epsilon}(y)\cap X_t(S_r(x_0))\neq\emptyset}.
    \end{equation*}
    Therefore,
    \begin{align*}
        & \int_{I_\delta(t)} \sup_{x\in X_t(S_r(x_0))} \bra{\int_{B_{4\delta}(z_t)} {\epsilon(t,y)}^{-d}|\nabla u(t,y)|\ind_{|x-y|<2\epsilon(t,y)}\,dy}\,dr \\
        & \le \int_{B_{4\delta}(z_t)} {\epsilon(t,y)}^{-d}|\nabla u(t,y)| \bra{\int_{I_\delta(t)} \ind_{B_{2\epsilon(t,y)}(y)\cap X_t(S_r(x_0))\neq\emptyset} \,dr}\,dy \\
        & \le \int_{B_{4\delta}(z_t)}\abs{I_\delta(t)\cap r_t(B_{2\epsilon(t,y)}(y))}\,{\epsilon(t,y)}^{-d}|\nabla u(t,y)|\,dy.
    \end{align*}

    \medskip
    By Lemma \ref{lem:goodcoordinates}
    \begin{equation*}
        \abs{I_\delta(t)\cap r_t(B_{2\epsilon(t,y)}(y))} \le 4\epsilon(t,y)\norm{\ind_{I_\delta(t)}(r_t)\nabla r_t}_{L^\infty(\T^d)},
    \end{equation*}
    and by \eqref{eq:radialcoordinateestimates}, the set of `good' radii \eqref{eq:goodradii4}, and the Gronwall bound \eqref{eq:gronwallspherebound},
    \begin{equation*}
        \abs{I_\delta(t)\cap r_t(B_{2\epsilon(t,y)}(y))} \le 4\epsilon(t,y)\exp(1).
    \end{equation*}
    Therefore, \eqref{eq:goodradiibound} becomes
    \begin{align}\label{eq:codimension1bound}
        |(0,\delta)\setminus I_\delta(0)| \lesssim \int_0^{T_0} \ind_{\epsilon_0 \le \inf\epsilon(t,\cdot) <\infty}(t)
        \int_{B_{4\delta}(z_t)}\epsilon(t,y)^{1-d}|\nabla u(t,y)|\,dy\,dt,
    \end{align}
    where we have gained a factor $\epsilon(t,y)$ over the standard Gronwall bound \eqref{eq:cauchylipschitz} by integrating over the set of radii.

    \medskip
    We now recall the definition of the (spatial) maximal function
    \begin{equation*}
        Mf(t,x) = \sup_{r>0} \set{\frac{1}{|B_r|}\int_{B_r(x)}|f(t,y)|\,dy}.
    \end{equation*}
    By \eqref{eq:finiteepsilon}, when $\epsilon(t,\cdot)<\infty$ we have the bound
    \begin{equation*}
        M\rho(t,x) \gtrsim \epsilon(t,x)^{-d} K,
    \end{equation*}
    and so we may bound \eqref{eq:codimension1bound} by
    \begin{equation*}
        |(0,\delta)\setminus I_\delta(0)| \lesssim K^{-(d-1)/d}\int_0^{T_0}\int_{B_{4\delta}(z_t)}(M\rho(t,x))^{1-1/d}|\nabla u(t,x)|\,dx\,dt,
    \end{equation*}
    where the support $B_{4\delta}(z_t)$ is in terms of the reference set only. Now, by taking $C_0>0$ in \eqref{eq:Kcondition} large if necessary,
    \begin{equation*}
        |I_\delta(0)|\ge\delta/2.
    \end{equation*}
    In particular, by \eqref{eq:gronwallspherebound}, for all $r \in I_\delta(0)$, for all $t\in [0,T_0]$,
    \begin{equation*}
        \sup_{x\in X_t(S_r(x_0))}\norm{D (X_t^{-1})(x)}_{\mathrm{op}}\le\exp(1).
    \end{equation*}
    From now on we use the shorthand
    \begin{equation*}
        I_\delta = I_\delta(0).
    \end{equation*}

    \noindent \medskip \textbf{Step 2.} We now construct an appropriate test function whose gradient is supported on the set of `good' radii $|I_\delta|\ge\delta/2$. To this end, we rewrite
    \begin{equation*}
        \int_{I_\delta}\abs{\int_{B_r(x_0)}\rho(T_0,x)\,dx}\,dr = \int_{\T^d} \rho(T_0)\bra{\int_{I_\delta} \ind_{B_r(x_0)}(x) w(r)\,dr}\,dx,
    \end{equation*}
    for the weight $w:I_\delta \to [-1,1]$,
    \begin{equation*}
        w(r) = \operatorname{sgn}\int_{B_r(x_0)}\rho(T_0,x)\,dx.
    \end{equation*}
    By Lemma \ref{lem:testfunction} with the Borel set $I_\delta \subset(0,\delta)$ and weight $w(r)$, there exists a Lipschitz test function $\phi(t,x) \in W^{1,\infty}([0,T_0]\times\T^d;\R)$ such that
    \begin{equation*}
        \int_{\T^d} \rho(T_0,x)\phi(T_0,x)\,dx = \int_{I_\delta} \abs{\int_{B_r(x_0)}\rho(T_0,x)\,dx}\,dr,
    \end{equation*}
    with
    \begin{gather}
        \partial_t\phi+\bar{u}\cdot\nabla\phi = 0, \qquad \supp \phi(t,\cdot) \subset X_t(\overline{B_\delta(x_0)})\subset B_{2\delta}(z_t), \label{eq:testfunctionproperties2}
    \end{gather}
    (by \eqref{eq:referenceflow}), and 
    \begin{equation}
        \Lip_x \phi(t,\cdot) \le \exp(1). \label{eq:testfunctionproperties}
    \end{equation}
    Since $\phi\in W^{1,\infty}([0,T_0]\times\T^d;\R)$ is an admissible test function for the distributional equation $\partial_t\rho + \nabla\cdot(u\rho)=0$ with $\rho(0,\cdot)=0$, then
    \begin{align}
        \int_{I_\delta} \abs{\int_{B_r(x_0)}\rho(T_0,x)\,dx}\,dr & = \int_0^{T_0} \int_{\T^d}\rho\bra{\partial_t + u\cdot\nabla}\phi\,dx\,dt,\notag \\
        & = \int_0^{T_0} \int_{B_{2\delta}(z_t)}\rho\bra{u-\bar{u}}\cdot\nabla\phi\,dx\,dt, \label{eq:testremainder}
    \end{align}
    by \eqref{eq:testfunctionproperties2}. To estimate the remainder, we split into separate cases depending on the definition of $\bar{u}$.
    
    \medskip
    \noindent \textit{Case 1.} For $t\in[0,{T_0}]$ such that $\norm{u(t,\cdot)}_{W^{1,1}} > N$, then $u_N=0$ and so 
    \begin{equation*}
        \bar{u}(t,x) = 0,
    \end{equation*}
    and we bound \eqref{eq:testremainder} by the flux
    \begin{align*}
        \int_{B_{2\delta}(z_t)} \rho (u-\bar{u})\cdot\nabla\phi\,dx & = \int_{B_{2\delta}(z_t)} \rho u\cdot\nabla\phi\,dx \\
        & \lesssim \int_{B_{2\delta}(z_t)} |\rho| |u|\,dx,
    \end{align*}
    by \eqref{eq:testfunctionproperties}.
    
    \medskip
    \noindent \textit{Case 2.} For $t\in[0,{T_0}]$ such that $\inf_{\T^d} \epsilon(t,\cdot) <\epsilon_0$, then
    \begin{equation*}
        \bar{u}(t,x) = v_t = (u_N*\varphi_{2\delta})(t,z_t)
    \end{equation*}
    and we bound by $\rho, u\rho \in L^1$,
    \begin{align*}
        \int_{B_{2\delta}(z_t)} \rho (u-\bar{u})\cdot\nabla\phi\,dx & = \int_{B_{2\delta}(z_t)} \rho (u-v_t)\cdot\nabla\phi\,dx \\
        & \lesssim \int_{B_{2\delta}(z_t)} |\rho| |u|\,dx + \norm{v_t}_{L_t^\infty}\int_{B_{2\delta}(z_t)} |\rho| \,dx,
    \end{align*}
    by \eqref{eq:testfunctionproperties}.
    
    \medskip
    \noindent \textit{Case 3 (affine cancellation).} For $t\in[0,{T_0}]$ such that $\norm{u(t,\cdot)}_{W^{1,1}} \le N$ and $\epsilon_0 \le \inf \epsilon(t,\cdot) < \infty$, then $u_N=u$ and by \eqref{eq:finiteepsilon}, \eqref{eq:epsilonbound}, for $x\in B_{2\delta}(z_t)$,
    \begin{equation*}
        \bar{u}(t,x) = (u*\varphi_{\epsilon(t,x)})(t,x), \qquad \int_{B_{2\epsilon(t,x)}(x)\cap B_{2\delta}(z_t)}|\rho(t)|\,dy = K, \qquad \epsilon(t,x)\le2\delta.
    \end{equation*}
    We now introduce any local approximation $A \in \R^{d\times d}$ of $\nabla u(t) \in L^1(\T^d;\R^{d\times d})$. Then, by Lemma \ref{lem:sobolevpoincare} with $f=\rho(t,\cdot)\ind_{B_{2\delta}(z_t)}$, we bound
    \begin{align*}
        \int_{B_{2\delta}(Z_t(x_0))} \rho (u-\bar{u})\cdot\nabla\phi\,dx & \lesssim \int_{B_{2\delta}(Z_t(x_0))} |\rho||u-u*\varphi_{\epsilon(t,x)}|\,dx \\
        & \lesssim K^{1/d}\int_{B_{4\delta}(z_t)} (M\rho(t,x))^{1-1/d} |\nabla u(t,x) - A|\,dx.
    \end{align*}

    \medskip
    \noindent \textit{Case 4 (incompressibility).} For $t\in[0,{T_0}]$ such that $\norm{u(t,\cdot)}_{W^{1,1}} \le N$ and $\epsilon(t,\cdot) \equiv \infty$, then $u_N=u$,
    \begin{equation}\label{eq:infiniteepsilonproof}
        \bar{u}(t,x) = v_t = (u*\varphi_{2\delta})(t,z_t), \qquad \int_{B_{2\delta}(z_t)}|\rho(t)|\,dy < K.
    \end{equation}
    We now introduce the local approximation,
    \begin{equation}\label{eq:localrhoapprox}
        c_\delta(t,z)=\frac{1}{|B_{2\delta}|}\int_{B_{2\delta}(z)}\rho(t,y)\,dy.
    \end{equation}
    Write $c=c_\delta(t,z_t)$. Since $\nabla c=0$, $\nabla \cdot (u-v_t)=0$, and $\phi(t,\cdot)$ is supported inside $B_{2\delta}(z_t)$ by \eqref{eq:testfunctionproperties2}, we have
    \begin{align*}
        \int_{B_{2\delta}(z_t)} \rho (u-\bar{u})\cdot\nabla\phi\,dx & = \int_{B_{2\delta}(z_t)} (\rho-c) (u-v_t)\cdot\nabla\phi\,dx.
    \end{align*}
    By \eqref{eq:infiniteepsilonproof} $\norm{c_\delta(t,z_t)\ind_{B_{2\delta}(z_t)}}_{L^1} \lesssim K$. We then bound the right-hand side by Lemma \ref{lem:sobolevpoincareinfty} with $f=(\rho-c)\ind_{B_{2\delta}(z_t)}$,
    \begin{align*}
        \int_{B_{2\delta}(z_t)} \rho (u-\bar{u})\cdot\nabla\phi\,dx & \lesssim \norm{f}_{L^1}^{1/d}\int_{B_{2\delta}(z_t)} (M_{4\delta}(\rho(t,\cdot)-c_\delta(t,z_t))(x))^{1-1/d} |\nabla u(t,x)|\,dx \\
        & \lesssim K^{1/d}\int_{B_{2\delta}(z_t)} (M_{4\delta}(\rho(t,\cdot)-c_\delta(t,z_t))(x))^{1-1/d} |\nabla u(t,x)|\,dx,
    \end{align*}
    in terms of the local maximal function:
    \begin{equation*}
        M_\delta f(x) = \sup_{0<r<\delta}\frac{1}{|B_r|}\int_{B_r(x)}|f(y)|\,dy.
    \end{equation*}

    \medskip
    Putting everything together, the bound \eqref{eq:testremainder} becomes
    \begin{align}
        & \int_{I_\delta} \abs{\int_{B_r(x_0)}\rho(T_0,x)\,dx}\,dr \label{eq:everythiingbound} \\
        & \lesssim \int_0^{T_0} \int_{B_{2\delta}(z_t)} |\rho| |u| \bra{\ind_{\{\norm{u(t,\cdot)}_{W^{1,1}}>N\}}(t) + \ind_{\{\inf \epsilon(t,\cdot)<\epsilon_0\}}(t)}\,dx\,dt\notag \\
        & \quad + \norm{v_t}_{L_t^\infty}\int_0^{T_0} \int_{B_{2\delta}(z_t)} |\rho| \ind_{\{\inf \epsilon(t,\cdot)<\epsilon_0\}}(t)\,dx\,dt\notag \\
        & \quad + K^{1/d} \int_0^{T_0} \inf_{A\in\R^{d\times d}}\int_{B_{4\delta}(z_t)} (M\rho(t))^{1-1/d} |\nabla u(t) - A|\,dx \,dt\notag \\
        & \quad + K^{1/d}\int_0^{T_0} \int_{B_{2\delta}(z_t)} (M_{4\delta}(\rho(t,\cdot)-c_\delta(t,z_t))(x))^{1-1/d} |\nabla u|\,dx\,dt.\notag
    \end{align}

    \noindent \medskip \textbf{Step 3.} We now wish to integrate this bound over $x_0$, and take the limits $\epsilon_0\to0$, $N\to\infty$ (in that order). To write the bound only in terms of the reference flow \eqref{eq:reference}, we must first remove the dependence on the set $I_\delta \subset(0,\delta)$. To this end we consider instead the infimum
    \begin{align*}
        \mathcal{A} = \inf_{r\in(0,\delta)}\frac{1}{|B_r|}\abs{\int_{B_r(x_0)}\rho(T_0)\,dx}.
    \end{align*}
    For $\delta\le1/2$ and $0<r<\delta$, the ball $B_r\subset\T^d$ satisfies $|B_r|\gtrsim r^d$, and since $|I_\delta|\ge\delta/2$,
    \begin{align*}
        \int_{I_\delta} \abs{\int_{B_r(x_0)}\rho(T_0)\,dx}\,dr & \gtrsim \int_{I_\delta} \mathcal{A}r^d\,dr \\
        & \gtrsim \int_0^{\delta/2} \mathcal{A}r^d\,dr \\
        & \gtrsim \delta^{d+1}\mathcal{A}.
    \end{align*}
    Therefore,
    \begin{equation*}
        \inf_{r\in(0,\delta)}\frac{1}{|B_r|}\abs{\int_{B_r(x_0)}\rho(T_0)\,dx} \lesssim \delta^{-d-1} \int_{I_\delta} \abs{\int_{B_r(x_0)}\rho(T_0,x)\,dx}\,dr.
    \end{equation*}
    Whenever $\epsilon(t,\cdot)<\infty$, $\epsilon(t,\cdot)>0$ is Lipschitz and so $\inf_{\T^d} \epsilon(t,\cdot)>0$ (otherwise $\inf_{\T^d} \epsilon(t,\cdot)=\infty$). Thus
    \begin{equation*}
        \ind_{\{\inf \epsilon(t,\cdot)<\epsilon_0\}}(t) \xrightarrow{\epsilon_0\to0} 0, \qquad \text{for every } t \in [0,T_0]
    \end{equation*}
    Using that $u\rho,\rho \in L^1([0,T]\times\T^d)$ and $v_t$ is bounded for fixed $N,\delta$, sending $\epsilon_0\to0$ in \eqref{eq:everythiingbound} gives the bound
    \begin{align}
        & \inf_{r\in(0,\delta)}\frac{1}{|B_r|}\abs{\int_{B_r(x_0)}\rho(T_0)\,dx} \label{eq:everythiingbound2} \\
        & \lesssim \delta^{-d-1}\int_0^{T_0} \int_{B_{2\delta}(z_t)} |\rho| |u| \ind_{\{\norm{u(t,\cdot)}_{W^{1,1}}>N\}}\,dx\,dt\notag \\
        & \quad + \delta^{-d-1}K^{1/d} \int_0^{T_0} \inf_{A\in\R^{d\times d}}\int_{B_{4\delta}(z_t)} (M\rho(t,x))^{1-1/d} |\nabla u(t,x) - A|\,dx \,dt\notag \\
        & \quad + \delta^{-d-1}K^{1/d}\int_0^{T_0} \int_{B_{2\delta}(z_t)} (M_{4\delta}(\rho(t,\cdot)-c_\delta(t,z_t))(x))^{1-1/d} |\nabla u(t,x)|\,dx\,dt.\notag
    \end{align}

    \medskip
    In order to write the bound independent of $N\in\N$, we must first substitute our choice $K(x_0)>0$, and then integrate over $x_0 \in \T^d$. Taking equality in \eqref{eq:Kcondition} when $\mathcal{I}_\delta>0$,
    \begin{align*}
        \delta^{-1}K^{1/d} = \bra{C_0\delta^{-d}\int_0^{T_0} \int_{B_{4\delta}(z_t)} (M\rho)^{1-1/d} |\nabla u|\,dx \,dt}^{1/(d-1)}. 
    \end{align*}
    (or if $\mathcal{I}_\delta=0$, let $K\downarrow0$). Since $\nabla\cdot u=0$, the reference flow \eqref{eq:reference} is measure preserving. Hence, substituting $z_t = Z_t(x_0)$, we have, for instance
    \begin{align*}
        & \int_{\T^d} \bra{\delta^{-d}\int_0^{T_0} \int_{B_{4\delta}(Z_t(x_0))} (M\rho)^{1-1/d} |\nabla u|\,dx \,dt}\,dx_0 \\
        & = \int_0^{T_0} \int_{\T^d} (M\rho)^{1-1/d} |\nabla u|\bra{\int_{\T^d}\delta^{-d}\ind_{|x-Z_t(x_0)|\le4\delta}\,dx_0}\,dx \,dt \\
        & \lesssim \int_0^{T_0} \int_{\T^d} (M\rho)^{1-1/d} |\nabla u|\,dx \,dt.
    \end{align*}
    Therefore, by H\"older, we obtain the following bound, where the outer infimum is over smooth matrix fields $A \in C^\infty([0,T_0]\times\T^d;\R^{d\times d})$,
    \begin{align}
        & \Norm{\delta^{-d-1}K^{1/d} \int_0^{T_0} \inf_{A\in\R^{d\times d}}\int_{B_{4\delta}(z_t)} (M\rho(t))^{1-1/d} |\nabla u(t) - A|\,dx \,dt}_{L_{x_0}^{1-1/d}}\notag \\
        & \lesssim \mathcal{I}^{1/(d-1)} \inf_{A\in C^\infty}\int_0^{T_0} \int_{\T^d} \int_{\T^d} (M\rho(t,x))^{1-1/d} |\nabla u(t,x) - A(t,z)|\delta^{-d}\ind_{|x-z|\le4\delta}\,dz\,dx \,dt, \label{eq:secondterm}
    \end{align}
    where
    \begin{equation*}
        \mathcal{I} = \int_0^{T_0} \int_{\T^d} (M\rho)^{1-1/d} |\nabla u|\,dx \,dt,
    \end{equation*}
    and $L^{1-1/d}$ denotes the Lebesgue quasi-norm with $1-1/d \in (0,1)$. Similarly, for the third term in \eqref{eq:everythiingbound2}, we have the bound
    \begin{align}
        & \Norm{\delta^{-d-1}K^{1/d} \int_0^{T_0} \int_{B_{2\delta}(z_t)} (M_{4\delta}(\rho(t,\cdot)-c_\delta(t,z_t))(x))^{1-1/d} |\nabla u(t,x)|\,dx \,dt}_{L_{x_0}^{1-1/d}}\notag \\
        & \lesssim \mathcal{I}^{1/(d-1)} \int_0^{T_0} \int_{\T^d} \int_{\T^d} (M_{4\delta}(\rho(t,\cdot)-c_\delta(t,z))(x))^{1-1/d} |\nabla u(t,x)|\delta^{-d}\ind_{|x-z|\le2\delta}\,dz\,dx \,dt. \label{eq:thridterm}
    \end{align}
    For the first term in \eqref{eq:everythiingbound2}, we use that $\norm{\cdot}_{L^{1-1/d}}\le \norm{\cdot}_{L^1}$ on the torus,
    \begin{align}
        & \Norm{\delta^{-d-1}\int_0^{T_0} \int_{B_{2\delta}(z_t)} |\rho| |u| \ind_{\{\norm{u(t,\cdot)}_{W^{1,1}}>N\}}\,dx\,dt}_{L_{x_0}^{1-1/d}}\notag \\
        & \lesssim \delta^{-1}\int_0^{T_0} \int_{\T^d} |\rho| |u| \ind_{\{\norm{u(t,\cdot)}_{W^{1,1}}>N\}}\,dx\,dt. \label{eq:firstterm}
    \end{align}
    We now send $N\to \infty$. We note that the bounds \eqref{eq:secondterm} and \eqref{eq:thridterm} are already independent of $N\in\N$. Moreover, since
    \begin{equation*}
        u(t,\cdot) \in W^{1,1}(\T^d;\R^d) \qquad \text{for a.e. } t\in[0,T_0],
    \end{equation*}
    and $u\rho \in L^1([0,T]\times\T^d)$, then the bound \eqref{eq:firstterm} vanishes as $N\to\infty$. Putting everything together, \eqref{eq:everythiingbound2} becomes,
    \begin{align}
        & \Norm{\inf_{r\in(0,\delta)}\frac{1}{|B_r|}\abs{\int_{B_r(x_0)}\rho(T_0)\,dx}}_{L_{x_0}^{1-1/d}} \label{eq:everythiingbound3} \\
        & \lesssim \mathcal{I}^{1/(d-1)} \inf_{A\in C^\infty}\int_0^{T_0} \int_{\T^d} \int_{\T^d} (M\rho(t,x))^{1-1/d} |\nabla u(t,x) - A(t,z)|\delta^{-d}\ind_{|x-z|\le4\delta}\,dz\,dx \,dt \label{eq:finalterm1} \\
        & \quad + \mathcal{I}^{1/(d-1)} \int_0^{T_0} \int_{\T^d} \int_{\T^d} (M_{4\delta}(\rho(t,\cdot)-c_\delta(t,z))(x))^{1-1/d} |\nabla u(t,x)|\delta^{-d}\ind_{|x-z|\le2\delta}\,dz\,dx \,dt, \label{eq:finalterm2}
    \end{align}
    with
    \begin{equation*}
        \mathcal{I} = \int_0^{T_0} \int_{\T^d} (M\rho)^{1-1/d} |\nabla u|\,dx \,dt.
    \end{equation*}
    
    \noindent \medskip \textbf{Step 4.} We now show that, under the assumption $\mathcal{I}<\infty$, both \eqref{eq:finalterm1} and \eqref{eq:finalterm2} vanish as $\delta\to0$.
    
    \medskip
    \noindent \textit{Choice of $A(t,z)$.} Assume $\mathcal{I}<\infty$, then $\nabla u \in L^1(d\mu)$ with respect to the measure $d\mu = (M\rho)^{1-1/d} dxdt$, where we note that $(M\rho)^{1-1/d} \in L^1(\T^d\times[0,T_0])$ by the weak-type $(1,1)$ estimate \cite[Theorem~2.1.6]{grafakos2014classical}, which gives $\|(M\rho(t))^{1-1/d}\|_{L^1}\lesssim \|\rho(t)\|_{L^1}^{1-1/d}$. The latter is integrable on $[0,T_0]$. Then, by density of smooth functions in $L^1(d\mu)$, there exists a smooth approximation $A_\eta(t,z)\in C_c^\infty(\T^d\times[0,T_0];\R^{d\times d})$,
    \begin{equation*}
        \int_0^{T_0} \int_{\T^d} (M\rho(t,x))^{1-1/d} |\nabla u(t,x) - A_\eta(t,x)|\,dx \,dt \le \eta, \qquad \text{for any } \eta>0,
    \end{equation*}
    and so we bound \eqref{eq:finalterm1} by
    \begin{align*}
        & \inf_{A\in C^\infty([0,T]\times\T^d; \R^{d\times d})}\int_0^{T_0} \int_{\T^d} \int_{\T^d} (M\rho(t,x))^{1-1/d} |\nabla u(t,x) - A(t,z)|\delta^{-d}\ind_{|x-z|\le4\delta}\,dz\,dx \,dt \\
        & \lesssim \eta + \int_0^{T_0} \int_{\T^d} \int_{\T^d} (M\rho(t,x))^{1-1/d} |A_\eta(t,x) - A_\eta(t,z)|\delta^{-d}\ind_{|x-z|\le4\delta}\,dz\,dx \,dt \\
        & \lesssim \eta + \delta \norm{\nabla A_\eta}_{L^\infty([0,T_0]\times\T^d)}\norm{(M\rho)^{1-1/d}}_{L^1([0,T_0]\times\T^d)}.
    \end{align*}
    The second term tends to zero as $\delta\to0$ with $\eta>0$ fixed, while the first term can subsequently be made arbitrarily small, hence
    \begin{equation*}
        \lim_{\delta\to0}\bra{\inf_{A\in C^\infty}\int_0^{T_0} \int_{\T^d} \int_{\T^d} (M\rho(t,x))^{1-1/d} |\nabla u(t,x) - A(t,z)|\delta^{-d}\ind_{|x-z|\le4\delta}\,dz\,dx \,dt} = 0.
    \end{equation*}

    \medskip
    \noindent \textit{Choice of $c(t,z)$.} With the choice \eqref{eq:localrhoapprox},
    \begin{equation*}
        c_\delta(t,z) = \frac{1}{|B_{2\delta}|}\int_{B_{2\delta}(z)}\rho(t,y)\,dy,
    \end{equation*}
    we have the following point-wise estimate for $|x-z|\le2\delta$, using $B_{2\delta}(z)\subset B_{4\delta}(x)$,
    \begin{align*}
        M_{4\delta} (\rho - c_\delta(t,z))(t,x) & = \sup_{0<r<4\delta}\frac{1}{|B_r|}\int_{B_r(x)}\abs{\rho(t,y)-\frac{1}{|B_{2\delta}|}\int_{B_{2\delta}(z)}\rho(t,y')\,dy'}\,dy \\
        & \le \sup_{0<r<4\delta}\frac{1}{|B_r|}\int_{B_r(x)}\abs{\rho(t,y)-\rho(t,x)}\,dy \\
        & \quad + \sup_{0<r<4\delta}\frac{1}{|B_r|}\int_{B_r(x)}\frac{1}{|B_{2\delta}|}\int_{B_{2\delta}(z)}|\rho(t,x)-\rho(t,y')|\,dy'\,dy \\
        & \lesssim \sup_{0<r<4\delta}\frac{1}{|B_r|}\int_{B_r(x)}\abs{\rho(t,y)-\rho(t,x)}\,dy \\
        & \xrightarrow{\delta\to0}0,
    \end{align*}
    at any Lebesgue point $x\in\T^d$ of $\rho(t,\cdot)$. Therefore, defining
    \begin{equation*}
        \mathrm{osc}_{\delta}\rho(t,x)=\sup_{0<r<\delta}\frac{1}{|B_r|}\int_{B_r(x)}\abs{\rho(t,y)-\rho(t,x)}\,dy \lesssim M\rho(t,x),
    \end{equation*}
    which is dominated by $M\rho(t,x)$, we bound \eqref{eq:finalterm2} by
    \begin{align*}
        & \int_0^{T_0} \int_{\T^d} \int_{\T^d} (M_{4\delta}(\rho(t,\cdot)-c_\delta(t,z))(x))^{1-1/d} |\nabla u(t,x)|\delta^{-d}\ind_{|x-z|\le2\delta}\,dz\,dx \,dt \\
        & \lesssim \int_0^{T_0} \int_{\T^d} (\mathrm{osc}_{4\delta}\rho(t,x))^{1-1/d} |\nabla u(t,x)|\,dx \,dt.
    \end{align*}
    Finiteness of $\mathcal{I}<\infty$ and the dominated convergence theorem then tells us that this vanishes as $\delta\to0$.
    
    \medskip
    Therefore, sending $\delta\to0$ in \eqref{eq:everythiingbound3} gives
    \begin{equation}\label{eq:finalbound}
        \lim_{\delta\to0}\Norm{\inf_{r\in(0,\delta)}\frac{1}{|B_r|}\abs{\int_{B_r(x_0)}\rho(T_0)\,dx}}_{L_{x_0}^{1-1/d}} = 0.
    \end{equation}
    At a Lebesgue point $x_0\in\T^d$ of $\rho(T_0,\cdot)\in L^1(\T^d;\R)$, we have that
    \begin{equation*}
        \lim_{\delta\to0}\inf_{r\in(0,\delta)}\frac{1}{|B_r|}\abs{\int_{B_r(x_0)}\rho(T_0)\,dx} = |\rho(T_0,x_0)|.
    \end{equation*}
    Hence Fatou's Lemma and \eqref{eq:finalbound} give $\norm{\rho(T_0)}_{L^{1-1/d}}=0$, and so $\rho(T_0)\equiv 0$. Since $T_0\in [0,T]$ was arbitrary such that the distributional trace is represented by $\rho(T_0)\in L^1(\T^d;\R)$, and this holds for a.e. $T_0\in[0,T]$, we deduce that $\rho \equiv 0$.
\end{proof}

\paragraph*{Proof of Theorem \ref{thm:sharpuniqueness}}

\begin{proof}
    We apply Theorem \ref{thm:wellposedness} with
    \begin{equation*}
        \nabla u\in L_t^{p_1}L_x^{p_2}, \qquad \rho \in L_t^{q_1}L_x^{q_2}.
    \end{equation*}
    We first bound,
    \begin{align*}
        \int_{\T^d}(M\rho(t,x))^{1-1/d}|\nabla u(t,x)|\,dx & \lesssim \norm{(M\rho(t,\cdot))^{1-1/d}}_{L^{p_2'}}\norm{\nabla u(t)}_{L^{p_2}} \\
        & \lesssim \norm{M\rho(t,\cdot)}_{L^{(1-1/d)p_2'}}^{1-1/d}\norm{\nabla u(t)}_{L^{p_2}}.
    \end{align*}
    Now, for
    \begin{equation}\label{eq:proofcritcal}
        \frac{1}{p_2} + \bra{1-\frac{1}{d}}\frac{1}{q_2} \le 1, \qquad (p_2,q_2) \ne (d,1),
    \end{equation}
    then,
    \begin{equation*}
        (1-1/d)p_2' \le q_2, \qquad (1-1/d)p_2' <1 \quad \text{if } q_2=1,
    \end{equation*}
    Now, the weak-type $(1,1)$ estimate for $q_2=1$, and the strong $L^{q_2}$ estimate for $q_2>1$, \cite[Theorem~2.1.6]{grafakos2014classical} then give for the range \eqref{eq:proofcritcal},
    \begin{align*}
        \norm{M\rho(t,\cdot)}_{L^{(1-1/d)p_2'}} & \lesssim \norm{\rho(t,\cdot)}_{L^{q_2}},
    \end{align*}
    Next, for
    \begin{equation*}
        \frac{1}{p_1} + \bra{1-\frac{1}{d}}\frac{1}{q_1} \le 1,
    \end{equation*}
    then,
    \begin{align*}
        \norm{\rho}_{L_t^{(1-1/d)p_1'}L_x^{q_2}} \lesssim \norm{\rho}_{L_t^{q_1}L_x^{q_2}},
    \end{align*}
    and so,
    \begin{align*}
        \int_0^T\int_{\T^d}(M\rho(t,x))^{1-1/d}|\nabla u(t,x)|\,dx\,dt \lesssim \norm{\rho}_{L_t^{q_1}L_x^{q_2}}^{1-1/d}\norm{\nabla u}_{L_t^{p_1}L_x^{p_2}}.
    \end{align*}
    Applying the same estimate for the difference of two solutions, Theorem \ref{thm:wellposedness} gives uniqueness for \eqref{eq:continuityintro} with $\rho \in L_t^{q_1}L_x^{q_2}$.

    \medskip
    To prove renormalisation, we argue as in \cite[Section~4]{ambrosio2014continuity}. Since $u\in L_t^{p_1}W_x^{1,p_2}$, there exists an a.e. invertible regular Lagrangian flow $X_t:\T^d\to\T^d$ of $u$,
    \begin{equation*}
        \begin{cases}
            \dot{X_t}(x) = u(t,X_t(x)), \quad \text{for a.e. } (t,x) \in [0,T]\times\T^d \\
            X_0 = \operatorname{id}, \\
            {(X_t)}_\#\mathcal{L}^d = \mathcal{L}^d.
        \end{cases}
    \end{equation*}
    Choose $t_0$ at which the distributional trace is represented by $\rho(t_0)\in L^{q_2}(\T^d;\R)$, see \cite[Remark~1.3]{ambrosio2014continuity}. By the transport formula \cite[Section~3]{ambrosio2014continuity},
    \begin{equation*}
        \widetilde\rho(t,x)=\rho(t_0,X_{t_0}(X_t^{-1}(x)))
    \end{equation*}
    is a renormalised solution in $L_t^\infty L_x^{q_2}$. We note that $u \in L_t^1 L_x^{q_2'}$ by Sobolev embedding and the condition \eqref{eq:sharpthreshold}. Therefore, $u\widetilde{\rho} \in L^1([0,T]\times\T^d)$. Applying Theorem \ref{thm:wellposedness} gives uniqueness forward and backward from $t_0$, and so $\rho=\widetilde\rho$. Taking the trace at $t=0$ gives
    \begin{equation*}
        \rho(t,\cdot)=\rho_0\circ X_t^{-1},
    \end{equation*}
    a renormalised solution.
\end{proof}

\paragraph*{Proof of Theorem \ref{thm:2deuler}}

\begin{proof}
    The equation \eqref{eq:2deuler} is the transport equation \eqref{eq:continuityintro}, with the additional requirement that the passive scalar is given by the curl of the vector field for a.e. $t\in[0,T]$,
    \begin{equation*}
        u(\cdot,t) \in W^{1,1}(\T^2;\R^2), \qquad \diver u(t,\cdot) = 0, \qquad \int_{\T^2}u(t,y)\,dy=0, \qquad \curl u(t,\cdot) = \omega(t,\cdot).
    \end{equation*}
    By the Biot--Savart law and the Calder\'on--Zygmund estimate \cite[Section~3]{liu2023energy}, $\omega\in L_t^{3/2}L_x^{3/2}$ implies $\nabla u\in L_t^{3/2}L_x^{3/2}$, and we may apply Theorem \ref{thm:sharpuniqueness} with $d=2$ and $p_i = q_i=3/2$.
    
    By Theorem \ref{thm:sharpuniqueness}, $\omega(t,\cdot)=\omega_0\circ X_t^{-1}$ for a.e.\ $t\in[0,T]$, where $X_t$ is the measure-preserving regular Lagrangian flow of $u \in L_t^{3/2} W_x^{1,3/2}$ \cite[Section~4]{ambrosio2014continuity}. In particular, $\omega(t,\cdot)$ and $\omega_0$ are equimeasurable for a.e. $t\in[0,T]$, which gives \eqref{eq:casimirs} and $\omega_0 \in L^{3/2}$. Moreover, the renormalised solution is strongly continuous by \cite[Theorem~1.1]{modena2018non},
    \begin{equation*}
        \omega \in C^0([0,T];L^{3/2}(\T^2;\R)), \qquad \omega_0 \in L^{3/2}(\T^2;\R).
    \end{equation*}
    In particular,
    \begin{equation*}
        u \in C_t^0 W_x^{1,3/2} \subset C_t^0 H_x^{2/3}, \qquad u_0 \in W^{1,3/2} \subset L^2.
    \end{equation*}
    Arguing as in \cite{boutros2025conservation} (see also \cite{lopes2006weak}), $u$ solves the weak Euler momentum equations on $\T^2$ for divergence-free test functions,
    \begin{equation*}
        \begin{cases}
            \partial_t u + \diver (u\otimes u) + \nabla p = 0, \\
            \diver u = 0, \\
            u(0,\cdot) = u_0.
        \end{cases}
    \end{equation*}
    Finally, since $u \in C_t^0 W_x^{1,3/2} \hookrightarrow L_t^3 W_x^{1/3,3}$, the commutator argument in \cite{constantin1994onsager} gives \eqref{eq:energy}.
\end{proof}

\section{Proofs of preliminary lemmas}\label{sec:lemmaproof}
\begin{proof}[Proof of Lemma \ref{lem:epsilonlipschitz}]
    Since $ f \in L^1$, the function
    \begin{equation*}
        h\mapsto\int_{B_{h/\kappa}(x)} | f(y)|\,dy,
    \end{equation*}
    is continuous, tends to zero as $h\to0$, and tends to $\norm{ f}_{L^1}$ as $h\to\infty$. Therefore, if the infimum is non-empty, then it is attained, and so
    \begin{equation*}
        \int_{B_{\epsilon(x)/\kappa}(x)} | f(y)|\,dy = K>0,
    \end{equation*}
    and $\epsilon(x)>0$. Since $B_{h/\kappa}(x)=\T^d$ for sufficiently large $h$, the infimum is empty if and only if
    \begin{equation*}
        \int_{\T^d}| f(y)|\,dy < K,
    \end{equation*}
    in which case $\epsilon\equiv\infty$ everywhere.
    
    We now prove the Lipschitz bound. Assume, for the sake of contradiction that $\epsilon<\infty$ is everywhere finite, and for some $x',x\in\T^d$,
    \begin{equation*}
        \epsilon(x')-\epsilon(x)> \kappa|x'-x|.
    \end{equation*}
    Then, by the definition \eqref{eq:epsilonlipschitz},
    \begin{equation*}
        \int_{B_{\epsilon(x)/\kappa+|x'-x|}(x')} | f(y)|\,dy < K = \int_{B_{\epsilon(x)/\kappa}(x)} | f(y)|\,dy.
    \end{equation*}
    In particular,
    \begin{equation}\label{eq:epsilonlipschitzcontradiction}
        \int_{B_{\epsilon(x)/\kappa+|x'-x|}(x')} | f(y)|\,dy < \int_{B_{\epsilon(x)/\kappa}(x)} | f(y)|\,dy.
    \end{equation}
    But
    \begin{equation*}
        B_{\epsilon(x)/\kappa}(x) \subset B_{\epsilon(x)/\kappa+|x'-x|}(x'),
    \end{equation*}
    contradicting \eqref{eq:epsilonlipschitzcontradiction}.
\end{proof}

\begin{proof}[Proof of Lemma \ref{lem:flowderivative}]
    We first rewrite
    \begin{align*}
        \bar{u}(x) & = \int_{\R^d} u(x-y) \epsilon(x)^{-d}\,\varphi\left(\frac{y}{\epsilon(x)}\right)\,dy \\
        & = \int_{\R^d} u(x-\epsilon(x)y) \,\varphi(y)\,dy,
    \end{align*}
    Therefore, for smooth $u$, and $\epsilon$ Lipschitz,
    \begin{align}\label{eq:derivativeindentity}
        \nabla \bar{u}(x) & = \int_{\R^d} \nabla u(x-\epsilon(x)y) \,\varphi(y)\,dy \\
        & \quad - \nabla\epsilon(x) \int_{\R^d} y\cdot\nabla u(x-\epsilon(x)y) \,\varphi(y)\,dy, \qquad \text{for a.e. } x \in  \T^d.\notag
    \end{align}
    By smooth approximation, the same equality holds for $u\in W^{1,1}(\T^d;\R^d)$.
    
    We aim to show, for any $h>0$, and any $\psi \in C_c^\infty(\R^d;\R)$ with $\psi(x)=0$ for $|x|\ge1$, that
    \begin{equation}\label{eq:scalebound}
        \abs{\int_{\R^d}\nabla u(x-hy)\,\psi(y)\,dy} \lesssim_{\psi} h^{-d} \int_{B_{h}(x)}|\nabla u(y)|\,dy,
    \end{equation}
    where the ball $B_h(x)\subset\T^d$ is intrinsic to the torus. Applying this estimate componentwise to \eqref{eq:derivativeindentity} with $\psi=\varphi$ and $\psi(y)=y_i\,\varphi(y)$, $i=1,\dots,d$, proves the desired bound \eqref{eq:flowderivative}.

    We first rewrite the integral \eqref{eq:scalebound} as
    \begin{equation*}
        \int_{\R^d}\nabla u(x-hy)\psi(y)\,dy = h^{-d}\int_{\R^d}\nabla u(x-y)\psi\bra{\frac{y}{h}}\,dy
    \end{equation*}
    We now periodise $\psi(y/h)$, to obtain $\hat{\psi}_h:\T^d\to\R$,
    \begin{equation}\label{eq:periodicpsi}
        \hat{\psi}_{h}(y) = \sum_{k\in \Z^d}\psi\bra{\frac{y+k}{h}},
    \end{equation}
    so that
    \begin{equation*}
        h^{-d}\int_{\R^d}\nabla u(x-y)\psi\bra{\frac{y}{h}}\,dy = h^{-d}\int_{[-1/2,1/2]^d}\nabla u(x-y)\hat{\psi}_h(y)\,dy.
    \end{equation*}
    We observe that, since $|\psi(y/h)| \lesssim \ind_{|y|\le h}$, there are at most $O(1+{h}^d)$ non-zero summands in \eqref{eq:periodicpsi}, and so
    \begin{equation*}
        |\hat{\psi}_h(y)| \lesssim_\psi (1+h^d)\ind_{|y|\le h}.
    \end{equation*}
    The bound on the support also uses that for $y \in [-1/2,1/2]^d$, then $|y|\le|y+k|$ for every $k\in\Z^d$.
    
    For $h\lesssim 1$ the bound \eqref{eq:scalebound} follows. For $h > \operatorname{diam}(\T^d)$, so that $B_h(x)=\T^d$, consider instead
    \begin{equation*}
        \nabla^d\hat{\psi}_{h}(y) = \sum_{k\in \Z^d}h^{-d}(\nabla^d\psi)\bra{\frac{y+k}{h}},
    \end{equation*}
    which again contains at most $O(1+h^d)$ non-zero summands, and so
    \begin{equation*}
        \norm{\nabla^d\hat{\psi}_h}_{L^\infty} \lesssim_\psi h^{-d}(1+h^d) \lesssim 1+h^{-d}
    \end{equation*}
    Repeated application of the $L^\infty(\T^d)$ Poincare-inequality ($\norm{f-\int_{\T^d}f}_{L^\infty} \lesssim \norm{\nabla f}_{L^\infty}$) gives, for $c_h = \int_{\T^d}\hat{\psi}_h = h^d \int_{\R^d}\psi$,
    \begin{equation*}
        \norm{\hat{\psi}_h-c_h}_{L^\infty} \lesssim \norm{\nabla^d\hat{\psi}_h}_{L^\infty} \lesssim_\psi 1+h^{-d}.
    \end{equation*}
    Therefore, since $\int_{\T^d}\nabla u=0$, $h\gtrsim1$,
    \begin{align*}
        \abs{\int_{\R^d}\nabla u(x-hy)\psi(y)\,dy} & = h^{-d}\abs{\int_{\T^d} \nabla u(x-y)\hat{\psi}_h(y)\;dy} \\
        & = h^{-d}\abs{\int_{\T^d} \nabla u(x-y)(\hat{\psi}_h(y)-c_h)\;dy}\\
        & \lesssim_\psi h^{-d}\int_{\T^d} |\nabla u(x-y)|\;dy,
    \end{align*}
    and $h > \operatorname{diam}(\T^d)$ implies $\T^d=B_h(x)$. This completes the proof of the estimate \eqref{eq:scalebound}, and therefore of the Lemma.
\end{proof}

\begin{proof}[Proof of Lemma \ref{lem:referenceflow}]
    We begin by writing, for any $h>0$,
    \begin{equation*}
        (u*\varphi_h)(x) = \int_{\R^d}u(x-hy)\,\varphi(y)\,dy.
    \end{equation*}
    We begin by estimating the difference
    \begin{equation*}
        |u*\varphi_\epsilon(x)-u*\varphi_\delta(x)|,
    \end{equation*}
    for $\delta \ge \epsilon$. Differentiating,
    \begin{align*}
        \frac{d}{dh} (u*\varphi_h)(x) & = \int_{\R^d} -y\cdot\nabla u(x-hy)\,\varphi(y)\,dy.
    \end{align*}
    Then, as in the proof of Lemma \ref{lem:flowderivative}, in particular the estimate \eqref{eq:scalebound},
    \begin{align*}
        \abs{\int_{\R^d} \nabla u(x-hy)\cdot y\varphi(y)\,dy} & \lesssim_{\varphi} h^{-d}\int_{B_h(x)} |\nabla u(y)|dy,
    \end{align*}
    where the ball $B_h(x)\subset\T^d$ is intrinsic to the torus. Therefore, for any $\delta \ge \epsilon$,
    \begin{align*}
        \abs{(u*\varphi_\epsilon)(x)-(u*\varphi_\delta)(x)} & \le \int_{\epsilon}^\delta \abs{\frac{d}{dh}(u*\varphi_h)(x)}\,dh \\
        & \lesssim \int_{\epsilon}^\delta h^{-d}\int_{B_h(x)} |\nabla u(y)|dy\,dh \\
        & = \int_{B_\delta(x)} |\nabla u(y)|\int_{\epsilon}^\delta h^{-d} \ind_{|x-y|\le h}\,dh\,dy \\
        & \lesssim \int_{B_\delta(x)} |\nabla u(y)| \min\set{\epsilon^{1-d},|x-y|^{1-d}}\,dy.
    \end{align*}
    
    Next, we estimate the difference
    \begin{equation*}
        |u*\varphi_\delta(x)-u*\varphi_\delta(z)|.
    \end{equation*}
    Differentiating along the straight line $x+s(z-x)$ (defined in $\R^d$ via lifts)
    \begin{align*}
        \frac{d}{ds} (u*\varphi_\delta)(x+s(z-x)) = \int_{\R^d} (z-x)\cdot\nabla u(x+s(z-x)-\delta y)\,\varphi(y)\,dy.
    \end{align*}
    Then, as in the proof of Lemma \ref{lem:flowderivative}, in particular the estimate \eqref{eq:scalebound},
    \begin{align*}
        \abs{\int_{\R^d} \nabla u((1-s)x+sz-\delta y)\,\varphi(y)\,dy} \lesssim_\varphi \delta^{-d} \int_{B_\delta(x+s(z-x))}|\nabla u(y)|\,dy,
    \end{align*}
    where the ball $B_\delta\subset\T^d$ is intrinsic to the torus. Therefore, since also $|x-z| \le \delta$, 
    \begin{align*}
        |(u*\varphi_\delta)(x) - (u*\varphi_\delta)(z)| & \le \int_0^1 \int_{B_\delta(x+s(z-x))}\delta^{1-d}|\nabla u(y)|\,dy\,ds \\
        & \le \int_{B_{2\delta}(z)}\delta^{1-d}|\nabla u(y)|\,dy.
    \end{align*}
    
    Next, recall that $\epsilon>0$ is such that
    \begin{equation*}
        \int_{B_{2\epsilon}(x)} |f(y)|\;dy \ge K,
    \end{equation*}
    therefore, for any $y \in \T^d$,
    \begin{equation*}
        \int_{B_{2\epsilon+|y-x|}(y)} |f(y')|\;dy' \ge K,
    \end{equation*}
    and so, for all $y\in\T^d$,
    \begin{equation}\label{eq:pointwisemaximalbound}
        Mf(y) \gtrsim (2\epsilon+|y-x|)^{-d}K,
    \end{equation}
    where $Mf$ denotes the maximal function:
    \begin{equation*}
        Mf(x) = \sup_{r>0} \frac{1}{|B_r|}\int_{B_r(x)}|f(y)|\,dy,
    \end{equation*}
    and on the torus $r^d \gtrsim |B_r|$. In particular, by \eqref{eq:pointwisemaximalbound}, for all $y \in \T^d$,
    \begin{equation*}
        \min\set{\epsilon^{1-d},|y-x|^{1-d}} \lesssim (2\epsilon+|y-x|)^{1-d} \lesssim K^{-(d-1)/d}(Mf(y))^{1-1/d},
    \end{equation*}
    and similarly, for $\delta \ge \epsilon$, $y \in B_{2\delta}(z)$, $x \in B_\delta(z)$, then $|y-x|\le3\delta$, and
    \begin{equation*}
        \delta^{1-d} \lesssim (2\epsilon+|y-x|)^{1-d} \lesssim K^{-(d-1)/d}(M f(y))^{1-1/d}.
    \end{equation*}
    Therefore, both
    \begin{gather*}
        \abs{(u*\varphi_\epsilon)(x)-(u*\varphi_\delta)(x)} \lesssim K^{-(d-1)/d}\int_{B_{\delta}(x)}(Mf(y))^{1-1/d}|\nabla u(y)|\,dy, \\
        |(u*\varphi_\delta)(x) - (u*\varphi_\delta)(z)| \lesssim K^{-(d-1)/d}\int_{B_{2\delta}(z)}(Mf(y))^{1-1/d}|\nabla u(y)|\,dy,
    \end{gather*}
    and since $B_\delta(x) \subset B_{2\delta}(z)$, we obtain the required bound.
\end{proof}

\begin{proof}[Proof of Lemma \ref{lem:goodradii}]
    This follows from the distributional identity,
    \begin{equation*}
        \frac{d}{dt}\int_{I_\delta(t)} \Gamma_r(t)\,dr = \int_{I_\delta(t)} \partial_t\Gamma_r(t)\,dr + \frac{d}{dt}|I_\delta(t)|.
    \end{equation*}
    It will be easier to work with the `stopped' integral
    \begin{equation*}
        \int_{(0,\delta)}\min\set{\Gamma_r(t),1}\,dr = \int_{I_\delta(t)}\Gamma_r(t)\,dr + \abs{(0,\delta)\setminus I_\delta(t)},
    \end{equation*}
    where we retained the discarded radii, but their contribution is 1 (at the stopping time). This integral is absolutely continuous with derivative
    \begin{align*}
        \frac{d}{dt}\int_{(0,\delta)}\min\set{\Gamma_r(t),1}\,dr & = \int_{(0,\delta)}\frac{d}{dt}\min\set{\Gamma_r(t),1}\,dr \\
        & = \int_{(0,\delta)}\ind_{\Gamma_r(t)\le1}\partial_t\Gamma_r(t)\,dr \\
        & = \int_{I_\delta(t)}\partial_t\Gamma_r(t)\,dr.
    \end{align*}
    Integrating from $0$ to $T$, and using that $\Gamma_r(T)=0$, we obtain
    \begin{align*}
        \int_{I_\delta(0)}\Gamma_r(0)\,dr + \abs{(0,\delta)\setminus I_\delta(0)} = \int_0^T\bra{\int_{I_\delta(t)}-\partial_t\Gamma_r(t)\,dr}\,dt.
    \end{align*}
    We conclude the proof by $\Gamma_r(0)\ge0$.
\end{proof}

\begin{proof}[Proof of Lemma \ref{lem:goodcoordinates}]
    We define the `good' coordinate 
    \begin{equation*}
        l(r) = \int_0^r \ind_{I_\delta}(s)\,ds, \qquad dl = dr \llcorner {I_\delta}, \qquad \nabla (l\circ r)(x) = \ind_{{I_\delta}}(r(x))\nabla r(x).
    \end{equation*}
    and since $dl = dr \llcorner {I_\delta}$,
    \begin{equation*}
        \abs{{I_\delta}\cap r(B_\epsilon(y))} = |l(r(B_\epsilon(y)))|, \qquad \Lip (l\circ r) \le \norm{\ind_{I_\delta}(r)\nabla r}_{L^\infty}.
    \end{equation*}
    Since $B_{\epsilon}(y)$ is connected, and $l\circ r$ is Lipschitz, $l(r(B_\epsilon(y)))$ is an interval, with the bound
    \begin{equation*}
        |l(r(B_\epsilon(y)))| \le 2\epsilon\Lip (l\circ r).
    \end{equation*}
\end{proof}

\begin{proof}[Proof of Lemma \ref{lem:testfunction}]
    That $\phi(t)$ is a (weak) solution to the transport equation follows immediately from the expression
    \begin{equation*}
        \phi(t,X_t(x))=\phi(T,x), \qquad \dot{X}_t = \bar{u}(t,X_t).
    \end{equation*}
    For the Lipschitz bound, we begin by rewriting the test function. Writing $r_t(x) = |X_t^{-1}(x)-x_0|$, then
    \begin{align*}
        \phi(t,x) & = \int_I \ind_{r_t(x)< r}w(r)\,dr \\
        & = \int_{r_t(x)}^\infty \ind_{I}(r)\;w(r)dr \\
        & = h(r_t(x)),
    \end{align*}
    with the integral finite since $\abs{I}<\infty$, and where
    \begin{equation*}
        h(r) = \int_r^\infty \ind_{I}(s)\;w(s)ds, \qquad h'(r) = -\ind_{I}(r) w(r).
    \end{equation*}
    Since $|w(r)|\le 1$,
    \begin{align*}
        |\nabla \phi(t,x)| & \le \ind_I(r_t(x))|\nabla r_t(x)| \\
        & \le \ind_I(r_t(x))\norm{D (X_t^{-1})(x)}_{\mathrm{op}} \quad \text{a.e.}
    \end{align*}
    The hypothesis gives
    \begin{align*}
        \norm{D (X_t^{-1})(x)}_{\mathrm{op}} \le \exp(1) \qquad \text{for a.e. } x \text{ with } r_t(x) \in I.
    \end{align*}
    Therefore, $|\nabla \phi(t,x)|\le\exp(1)$ a.e. For the space-time Lipschitz bound $\phi \in W^{1,\infty}([0,T]\times\T^d;\R)$, we observe that $\bar{u} \in L^\infty([0,T]\times\T^d;\R^d)$, and
    \begin{equation*}
        \partial_t\phi = -\bar{u}\cdot\nabla\phi.
    \end{equation*}
\end{proof}

\begin{proof}[Proof of Lemma \ref{lem:sobolevpoincare}]
    We first prove the following pointwise Sobolev bound in terms of the local Riesz potential. For every fixed $0<h\le 1/4$, and $A \in \R^{d\times d}$
    \begin{equation}\label{eq:sobolevriesz}
        |(u-u*\varphi_h)(x)| \lesssim \int_{B_h(x)} |\nabla u(y)-A| |x-y|^{1-d}\,dy \qquad \text{for a.e. } x\in\T^d,
    \end{equation}
    with the ball $B_h(x)\subset\T^d$ intrinsic to the torus, and the null set depending only on the representative of $u\in W^{1,1}$, in particular, independent of $h>0$. Therefore, we may substitute $h=\epsilon(x)$.
    
    We first prove this for smooth $u$ and every $x\in\T^d$. For $u\in W^{1,1}(\T^d;\R^d)$, smooth approximation proves \eqref{eq:sobolevriesz}. Continuity in $h$ of $u*\varphi_h$ and the integral over $B_h(x)$ implies the null set is independent of $h>0$.
    
    We may write
    \begin{align*}
        (u-u*\varphi_{h})(x) & = \int_{\R^d} (u(x)-u(x-y))\,\varphi_{h}(y)\,dy, \\
        & = \int_{\R^d} \bra{\int_0^1 y\cdot\nabla u(x-sy)\,ds}\varphi_{h}(y)\,dy, \\
        & = \int_0^1\int_{\R^d} \frac{y}{s}\cdot\nabla u(x-y)\varphi_{h}\bra{\frac{y}{s}}\;s^{-d}dy\,ds.
    \end{align*}
    Therefore, by the bounds on the mollifier $\varphi \in C_c^\infty(\R^d;\R)$, \eqref{eq:mollifier}, we have
    \begin{align*}
        |(u-u*\varphi_{h})(x)| & \lesssim \int_{\R^d} |y||\nabla u(x-y)| \bra{\int_0^1 s^{-d-1}\ind_{s\ge|y|/{h}}\,ds}h^{-d}\ind_{|y|\le h}\,dy \\
        & \lesssim \int_{\R^d} |\nabla u(x-y)||y|^{1-d}\ind_{|y|\le h}\,dy \\
        & = \int_{B_{h}(x)} |\nabla u(y)| |x-y|^{1-d}\,dy,
    \end{align*}
    where in the last line the ball $B_h(x)$ is intrinsic to the torus, and we may replace $|x-y|\le h$ with the torus distance for $h\le1/4$. We now let $A \in \R^{d\times d}$, and define the affine function $x\mapsto Ax$ from $\R^d$ to $\R^d$. Since $\varphi \in C_c^\infty(\R^d;\R)$ is an even mollifier,
    \begin{equation*}
        (Ax)*\varphi_h = Ax, \qquad \nabla(Ax) = A.
    \end{equation*}
    Since $h<1/2$, $Ax$ restricted to the ball $B_h(x)\subset \T^d$ is well-defined up to a constant, and so we can replace $u$ with $u-Ax$ in the above to deduce instead
    \begin{align*}
        |(u-u*\varphi_{h})(x)| & = |(u-Ax)(x)-((u-Ax)*\varphi_{h})(x)| \\
        & \lesssim \int_{B_{h}(x)} |\nabla u(y)-A| |x-y|^{1-d}\,dy.
    \end{align*}
    This completes the proof of \eqref{eq:sobolevriesz}.

    For $x \in B_\delta(z)$, $\epsilon(x) \le \delta < 1/2$, and so \eqref{eq:sobolevriesz} becomes
    \begin{equation*}
        |(u-u*\varphi_{\epsilon(x)})(x)| \lesssim \int_{B_{2\delta}(z)} |\nabla u(y)-A| |x-y|^{1-d}\ind_{|x-y|\le\epsilon(x)}\,dy.
    \end{equation*}
    Now, since $\Lip_x \epsilon \le 1/2$,
    \begin{equation*}
        |x-y|\le\epsilon(x) \implies \epsilon(x) \le 2\epsilon(y),
    \end{equation*}
    and so, integrating over $x \in B_\delta(z)$
    \begin{align}
        & \int_{B_\delta(z)}| f(x)||(u-u*\varphi_{\epsilon(x)})(x)|\,dx\notag \\
        & \qquad \lesssim \int_{B_\delta(z)}\int_{B_{2\delta}(z)}| f(x)||\nabla u(y)-A||x-y|^{1-d}\ind_{|x-y|\le\epsilon(x)}\,dy\,dx\notag \\
        & \qquad \lesssim \int_{B_{2\delta}(z)}|\nabla u(y)-A|\bra{\int_{B_{2\epsilon(y)}(y)}| f(x)||x-y|^{1-d}\,dx}dy. \label{eq:sobolevpoincareriesz}
    \end{align}
    Using the identity $|x-y|^{1-d} = (d-1)\int_{|x-y|}^\infty r^{-d}dr$, we can rewrite
    \begin{align*}
        & \int_{B_{2\epsilon(y)}(y)}| f(x)||x-y|^{1-d}\,dx \\
        & \qquad = (d-1)\int_{B_{2\epsilon(y)}(y)}| f(x)| \left(\int_0^\infty r^{-d}\ind_{|x-y|\le r}\,dr\right)\,dx \\
        & \qquad = (d-1)\int_0^\infty r^{-d}\bra{\int_{B_r(y)\cap B_{2\epsilon(y)}(y)}| f(x)|\,dx}\,dr.
    \end{align*}
    We bound the term in brackets by the maximal function $M f(y)$, or by $K$, depending on which is smaller. Recall the assumption
    \begin{equation*}
        \int_{B_{2\epsilon(y)}(y)}| f(x)|\,dx \le K,
    \end{equation*}
    and so
    \begin{align*}
        & (d-1)\int_0^\infty r^{-d}\bra{\int_{B_r(y)\cap B_{2\epsilon(y)}(y)}| f(x)|\,dx}\,dr \\
        & \qquad \lesssim \int_0^\infty \min\set{M f(y), r^{-d}K}\,dr \\
        & \qquad \lesssim K^{1/d} (M f(y))^{1-1/d}
    \end{align*}
    where in the last line we have split the integral at $r=K^{1/d} (M f(y))^{-1/d}$ if $K>0$. Putting everything together, \eqref{eq:sobolevpoincareriesz} becomes
    \begin{equation*}
        \int_{B_\delta(z)}| f(x)||(u-u*\varphi_{\epsilon(x)})(x)|\,dx \lesssim K^{1/d}\int_{B_{2\delta}(z)}(Mf(y))^{1-1/d}|\nabla u(y)-A|\,dy.
    \end{equation*}
\end{proof}

\begin{proof}[Proof of Lemma \ref{lem:sobolevpoincareinfty}]
    We estimate $u(x)-(u*\varphi_\delta)(z)$ for $|x-z|\le \delta$ similar to the proof of Lemma \ref{lem:sobolevpoincare}. For smooth $u$,
    \begin{align*}
        u(x) - (u*\varphi_\delta)(z) & = \int_{\R^d} (u(x)-u(z-y))\,\varphi_\delta(y)\,dy \\
        & = \int_{\R^d} \int_0^1 (x-z+y)\cdot\nabla u(x-s(x-z+y))\,\varphi_\delta(y)\,ds\,dy \\
        & = \int_0^1 \int_{B_{\delta s}(x-s(x-z))} \frac{x-y}{s}\cdot\nabla u(y)\,\varphi_\delta\bra{\frac{x-y}{s} - (x-z)}\,s^{-d}dy\,ds.
    \end{align*}
    By rewriting
    \begin{equation*}
        \frac{x-y}{s} - (x-z) = \frac{(z-y)+(1-s)(x-z)}{s},
    \end{equation*}
    and using that $x\in B_{\delta}(z)$, we see that the mollifier is only non-zero when both $|y-z| \le \delta$, and $|x-y|\le 2\delta s$. For $\delta\le1/4$, the ball $B_{\delta}(z)$ is intrinsic to the torus, and $|x-y|\le\delta$ agrees with the distance on the torus. Thus
    \begin{align}
        \abs{u(x) - (u*\varphi_\delta)(z)} & \lesssim \int_0^1 \int_{B_\delta(z)} \frac{|x-y|}{s}|\nabla u(y)|\delta^{-d}\ind_{|y-x| \le 2\delta s}\,s^{-d}dy\,ds\notag \\
        & = \int_{B_\delta(z)} |x-y||\nabla u(y)|\delta^{-d}\bra{\int_0^1s^{-d-1}\ind_{s\ge|y-x|/2\delta}\,ds}\,dy\notag \\
        & \lesssim \int_{B_\delta(z)} |\nabla u(y)||x-y|^{1-d}\,dy. \label{eq:anothersobolevbound}
    \end{align}
    Smooth approximation gives \eqref{eq:anothersobolevbound} also for $u \in W^{1,1}(\T^d;\R^d)$, for a.e. $x\in B_{\delta}(z)$. Therefore,
    \begin{align*}
        \int_{B_{\delta}(z)} |f(x)||u(x)-(u*\varphi_\delta)(z)|\,dx & \lesssim \int_{B_{\delta}(z)} |f(x)|\bra{\int_{B_{\delta}(z)}|\nabla u(y)||x-y|^{1-d}\,dy}\,dx \\
        & \le \int_{B_{\delta}(z)} |\nabla u(y)|\bra{\int_{B_{2\delta}(y)}|f(x)||x-y|^{1-d}\,dx}\,dy.
    \end{align*}
    As in Lemma \ref{lem:sobolevpoincare}, we use the identity $|x-y|^{1-d} = (d-1)\int_{|x-y|}^\infty r^{-d}dr$ to rewrite, for any integrable function $f \in L^1(\T^d;\R)$,
    \begin{align*}
        & \int_{B_{2\delta}(y)}|f(x)||x-y|^{1-d}\,dx \\
        & \qquad = (d-1)\int_{B_{2\delta}(y)}|f(x)| \left(\int_0^\infty r^{-d}\ind_{|x-y|\le r}\,dr\right)\,dx \\
        & \qquad = (d-1)\int_0^\infty \bra{r^{-d}\int_{B_r(y)\cap B_{2\delta}(y)}|f(x)|\,dx}\,dr \\
        & \qquad \lesssim \int_0^\infty \min\set{Mf(y),r^{-d}\norm{f}_{L^1}}\,dr \\
        & \qquad \lesssim\norm{f}_{L^1}^{1/d} (Mf(y))^{1-1/d},
    \end{align*}
    where we have split the final integral at $r= \norm{f}_{L^1}^{1/d}(Mf(y))^{-1/d}$. Thus
    \begin{align*}
        & \int_{B_{\delta}(z)} |f(x)||u(x)-(u*\varphi_\delta)(z)|\,dx \\
        & \qquad \lesssim \int_{B_{\delta}(z)} |\nabla u(y)|\bra{\int_{B_{2\delta}(y)}|f(x)||x-y|^{1-d}\,dx}\,dy \\
        & \qquad \lesssim \norm{f}_{L^1}^{1/d}\int_{B_{\delta}(z)} (M f(y))^{1-1/d}|\nabla u(y)|\,dy.
    \end{align*}
    To deduce the result, replace $f$ in the above with $f \ind_{B_\delta(z)}$, and note that for $x\in B_\delta(z)$,
    \begin{align*}
        M(f\ind_{B_\delta(z)})(x) & = \sup_{0<r} \frac{1}{|B_r|}\int_{B_r(x)\cap B_\delta(z)}|f(y)|\,dy \\
        & \le \sup_{0<r<2\delta} \frac{1}{|B_r|}\int_{B_r(x)}|f(y)|\,dy \\
        & = M_{2\delta}f(x),
    \end{align*}
    is bounded by the local maximal function.
\end{proof}

\bibliographystyle{plain}
\bibliography{bibliography}

\end{document}